\documentclass[12pt]{article}

\usepackage[utf8]{inputenc}
\usepackage[english]{babel}
\usepackage{authblk}
\usepackage{lipsum}
\usepackage{amsfonts}
\usepackage{graphicx}
\usepackage{epstopdf}
\usepackage{algorithmic}
\usepackage{amsopn}
\usepackage{amssymb}
\usepackage{amsmath}
\usepackage{amsthm}
\usepackage{xcolor}
\usepackage{lineno}
\usepackage{hyperref}
\usepackage{geometry}
\usepackage{titlesec}
\usepackage{array} 
\usepackage{multirow} 
\usepackage{url}
\usepackage{nicefrac}
\usepackage{dsfont}
\usepackage{bbm}
\usepackage{enumitem}
\usepackage{calc}
\usepackage[normalem]{ulem}
\usepackage[labelfont=bf]{caption}

\hypersetup{colorlinks=true, linkcolor=blue, citecolor=blue, urlcolor=blue}
\titleformat{\section}{\normalfont\large\bfseries}{\thesection.}{0.5em}{}
\titleformat{\subsection}{\normalfont\normalsize\bfseries}{\thesubsection.}{0.5em}{}
\titleformat{\subsubsection}{\normalfont\normalsize\bfseries}{\thesubsubsection.}{0.5em}{}
\titlespacing*{\paragraph}{\parindent}{\parskip}{0.5em}
\numberwithin{equation}{section}
\numberwithin{figure}{section}
\numberwithin{table}{section}
\DeclareGraphicsExtensions{.pdf,.png,.jpg}
\graphicspath{{pic/}}
\newcommand{\keywords}[1]{\par\medskip\noindent\textbf{Keywords:} #1}

\newtheorem{theorem}{Theorem}[section]
\newtheorem{proposition}[theorem]{Proposition}

\newtheorem{remark}[theorem]{Remark}
\newtheorem{definition}[theorem]{Definition}

\newcommand{\bnull}{\boldsymbol 0}
\renewcommand{\bf}{\boldsymbol f}
\newcommand{\bg}{\boldsymbol g}
\newcommand{\bn}{\boldsymbol n}

\newcommand{\bs}{\boldsymbol s}
\newcommand{\bu}{\boldsymbol u}

\newcommand{\bv}{\boldsymbol v}
\newcommand{\bw}{\boldsymbol w}

\newcommand{\bx}{\boldsymbol x}
\newcommand{\by}{\boldsymbol y}

\newcommand{\btheta}{\boldsymbol\theta}

\newcommand{\bxi}{\boldsymbol\xi}

\newcommand{\bnabla}{\boldsymbol\nabla}

\newcommand{\mC}{\mathbb C}

\newcommand{\mP}{\mathbb P}
\newcommand{\mR}{\mathbb R}
\newcommand{\mE}{\mathbb E}

\newcommand{\Tin}{T_{\mathrm{in}}}
\newcommand{\Tex}{T_{\mathrm{ex}}}

\newcommand{\WO}{W_{0}}
\newcommand{\LP}{L^{2}_{\mathbb{P}}}
\newcommand{\HD}{H_{\mathcal{D}}}
\newcommand{\GD}{\Gamma_{\mathcal D}}
\newcommand{\GN}{\Gamma_{\mathcal N}}
\newcommand{\GF}{\Gamma_{\mathcal F}}
\newcommand{\GR}{\Gamma_{\mathcal R}}
\newcommand{\Dbox}{D_{\rm box}}
\newcommand{\tf}{{t_f}}

\DeclareMathOperator{\dx}{\operatorname{d}\!\bx}
\DeclareMathOperator{\dt}{\operatorname{d}\! t}
\DeclareMathOperator{\ds}{\operatorname{d}\!\bs}
\DeclareMathOperator{\domega}{\operatorname{d}\!\omega}

\DeclareMathOperator{\F}{\operatorname{F}}

\DeclareMathOperator{\cov}{\operatorname{Cov}}

\renewcommand{\div}{\operatorname{div}}

\title{Shape optimization under uncertainty in quasilinear thermoelasticity}
\author[$\ast$]{Helmut Harbrecht}
\author[$\ast$]{Viacheslav Karnaev}
\affil[$\ast$]{Departement Mathematik und Informatik, 
	Universit\"at Basel, \newline 4051 Basel, Switzerland}
\date{\today}

\begin{document}
	
\maketitle

\renewcommand{\linenumberfont}{\tiny\color{gray}}

\begin{abstract}
We consider the optimization of the shape of 
a thermoelastic body with tem\-pera\-ture-dependent 
material parameters and uncertain external
temperature. We minimize the volume of the 
body subject to an upper bound on the expectation 
of the quadratic space-time cost functional of the 
von Mises stress. We derive the shape gradient of
the problem under consideration which enters
the level-set method to update the shape. The
finite element method is used to compute the
state and its adjoint. The uncertainty in the 
problem is addressed by means of high-dimensional 
sampling methods such as quasi-Monte Carlo and sparse 
grids. Numerical results are presented to verify the
feasibility of the proposed approach.
\end{abstract}


\section{Introduction}
In many engineering applications, mechanical 
structures are subjected to thermal loads that 
vary considerably both spatially and over time.
Thermoelasticity links the thermal and mechanical 
effects in materials, and describes how temperature 
changes and elastic deformation interact inside 
solid materials. Applications include components 
of aero engines and heat exchangers, or structures 
undergoing additive manufacturing. Depending on the 
operating or manufacturing conditions, the magnitude 
as well as the spatial and temporal distribution of 
the thermal loads may vary. Consequently, a shape which 
is well suited for one thermal load may give rise 
to high stresses for another. In addition, at high 
temperatures, changes in the thermal and mechanical 
properties of the material under consideration may 
also affect the stress distribution. 

This article is a continuation of our research 
on shape optimization in thermoelasticity. In
\cite{DAMBRINE2025}, we considered a thermoelastic 
body with constant material parameters subject to a 
random external temperature varying in space and time. 
Due to the linearity of the underlying model, the 
expectation of a quadratic stress functional and 
its shape derivative are deterministic as they are
completely determined by the first two statistical 
moments of the random input. This allowed us to compute 
both quantities by means of a low-rank approximation of
the covariance of the external temperature without 
resorting to sampling. In~\cite{DHK2026}, we extended 
the thermoelastic model to temperature-dependent 
material parameters and derived the shape 
derivative of a generic functional in the 
deterministic setting. 

In the present article, we now combine both aspects by 
considering shape optimization of a thermoelastic body 
with temperature-dependent material parameters under 
thermal uncertainties. More precisely, we model the 
external temperature entering the Robin boundary condition 
of the heat equation as a random field. We seek a shape of 
minimum volume subject to an upper bound on the expectation 
of the squared \(L^2\)-norm of the von Mises stress in space 
and time. From a mechanical point of view, controlling the 
maximum of the von Mises stress would be more relevant in
practice. However, since the \(L^\infty\)-norm is not shape 
differentiable in general, one usually considers \(L^p\)-norms 
instead, see, e.g., \cite{CDGM2025,HK2026}. For simplicity, 
however, we restrict ourselves here to the case \(p=2\).

Unlike the linear model, the nonlinear dependence 
of the state on the random input requires advanced
numerical techniques to calculate the expected functional 
and its shape derivative. Different methodologies have been 
proposed to account for uncertainties in shape optimization. 
In the case of small uncertainties, deterministic 
approximations based on first- and second-order Taylor 
expansions of the cost functional have been considered in\
\cite{AD2015}. For linear state equations and quadratic
objectives, a deterministic formulation of the optimization
problem has been derived in~\cite{DDH2015}. Shape optimization
under chance constraints has been addressed in~\cite{DGHM2025}. 
Sampling-based approaches have also been investigated in 
the literature. A stochastic gradient method was employed 
in~\cite{DGH2026} for a free boundary problem with a 
random interior boundary. For a free boundary problem 
with random diffusion, the level-set method was combined 
with quasi-Monte Carlo quadrature sampling using Halton 
points in~\cite{BCH2020}. Sparse-grid collocation was 
employed in~\cite{MKP2015} for optimal shape design under 
uncertainties and in~\cite{MHKP2016} for structural shape 
optimization under uncertain loads and material properties.

We are using the following approach in order to evaluate 
the expected functional and its shape derivative numerically. 
We first represent the random external temperature by a 
truncated Karhunen--Lo\`eve expansion. As a consequence, 
we encounter integration problems over the high-dimensional 
parameter domain. These are efficiently be approximated by 
quasi-Monte Carlo sampling from Halton or interlaced Sobol 
points and by sampling from anisotropic sparse grids, see, 
e.g., \cite{HHPS2018,HPS2017,KN2016,niederreiter, HKS2024} 
and the references therein. Moreover, quasi-Monte Carlo 
sampling has been employed in \cite{GKKSS2024} for optimal 
control problems governed by parabolic partial differential 
equations under uncertainty.

The rest of this article is organized as follows. In 
Section~\ref{sec:problem}, we introduce the thermoelastic 
model and state the shape optimization problem we consider. 
In Section~\ref{sct:calculus}, we employ the results 
of~\cite{DHK2026} to compute the shape derivative of 
the expected functional. In Section~\ref{sct:uq}, we 
reformulate the random optimization problem as a 
high-dimensional parametric problem by using the 
Karhunen--Lo\`eve expansion of the random external 
temperature. Then, in Section~\ref{sct:num}, we 
present numerical results. Especially. we compare 
the accuracy of three different sampling methods and 
investigate the influence of the number of sampling 
points on the optimized shape. Finally, we draw the
conclusions from this study in Section~\ref{sct:conclusio}.

\section{Problem formulation}\label{sec:problem}
We first introduce the notation and state the 
governing equations for the thermoelastic body. 
We model the external temperature in the Robin 
boundary condition as a random field. To account 
for this uncertainty, we minimize the volume 
subject to a constraint on the expectation of 
the von Mises functional.

\subsection{Notation}
Let \(D \subset \mR^d\), where \(d \in \{2,3\}\), 
be a bounded, connected domain with smooth boundary
\(\partial D\) which represents a thermoelastic body 
under consideration. We decompose the boundary into three 
disjoint parts \(\GD\), \(\GN\), and \(\GF\), so that
\[
	\partial D = \GD \cup \GN \cup \GF.
\]
The outward unit normal to \(\partial D\) is denoted by
\(\bn\) and we  set \(\GR := \GN \cup \GF\).

We consider the  thermoelastic body \(D\) over 
the time interval \(I := (0,\tf)\), where \(\tf>0\) 
is fixed. The state of the body is described by 
the temperature field \(T \colon I\times D \to \mR\) and 
the displacement field \(\bu \colon I\times D \to \mR^d\). 
Both the temperature exchange described by thermal
conductivity \(k\in C^2(\mR;\mR^+)\) and the specific 
heat capacity \(\widetilde C\in C^1(\mR;\mR^+)\) 
depend on the temperature. The mass density 
\(\widetilde\rho>0\) and the heat transfer coefficient 
\(\beta>0\) are constant. We define the volumetric heat 
capacity by \(\rho(T):=\widetilde\rho\,\widetilde C(T)\). 
We moreover assume that there exist positive constants
\(\rho_1,\rho_2,\rho_3,k_1,k_2,k_3\) such that the
following bounds hold for every \(s\in\mR\):
\begin{equation}\label{eq:parabolicity_condition}
    \begin{gathered}
        \rho_1 \leq \rho(s) \leq \rho_2,
        \quad
        k_1 \leq k(s) \leq k_2, \\
        |\rho'(s)| \leq \rho_3,
        \quad
        |k'(s)| \leq k_3.
    \end{gathered}
\end{equation}

The Duhamel--Neumann constitutive law gives 
the stress tensor as
\begin{equation}\label{eq:stress_tensor}
	\sigma(T,\bu):= \mC(T):\varepsilon(\bu) 
    + (T-\Tin)\boldsymbol{B}(T),
\end{equation}
where the strain tensor is defined by
\[
	\varepsilon(\bu)
	:= \frac{1}{2}\bigl(\boldsymbol\bnabla\bu
	+ (\boldsymbol\bnabla\bu)^\top\bigr),
	\quad
	[\boldsymbol\bnabla\bu]_{ij} := \partial_{x_j}u_i
\]
and
\[
	\mC(T):\varepsilon(\bu) = 2\mu(T)\varepsilon(\bu) 
	+ \lambda(T)\div(\bu)\boldsymbol{I},
	\quad
	\boldsymbol{B}(T) = -\alpha(T)\bigl(3\lambda(T)
    +2\mu(T)\bigr)\boldsymbol{I}.
\]
Here, \(\boldsymbol{I}\) denotes the identity 
matrix and \(\Tin\geq 0\) is the given initial 
temperature. In the remainder of this article, 
without loss of generality, we assume that 
\(\Tin = 0\). 

We consider the Young's modulus \(E \in C^1(\mR;\mR^+)\) and 
the thermal expansion coefficient \(\alpha \in C^1(\mR;\mR^+)\) to
be temperature-dependent, where \(\mR^+:=\{x \in\mR\mid x > 0\}\),
while the Poisson ratio \(\nu\in(0,1/2)\) is constant. The Lam\'e 
parameters are thus given by
\[
	\mu(T)=\frac{E(T)}{2\big(1+\nu\big)}, 
	\quad
	\lambda(T)=\frac{E(T)\nu}{\big(1+\nu\big)
    \big(1-2\nu\big)}.
\]
It is assumed that the stiffness tensor is uniformly 
elliptic and bounded on the space of symmetric 
matrices, uniformly in temperature. More precisely, 
there exist constants \(C_1,C_2>0\) such that
\begin{equation}\label{eq:ellipticity_condition}
	C_1|\bxi|^2 \leq \mC(s):\bxi:\bxi \leq C_2|\bxi|^2
	\quad\text{for all}\quad 
	s\in\mR
	\quad\text{and}\quad
	0\neq\bxi\in\mR^{d\times d}_{\text{sym}}.
\end{equation}
Therefore, the displacement field \(\bu\) depends 
on the temperature \(T\) through the thermo\-elastic 
coupling.

\subsection{Function spaces}
We next introduce the deterministic function spaces 
for the displacement and temperature fields related 
to the thermoelastic body $D$. For the displacement 
field, we introduce the space
\[
	\HD(I,D) := \bigl\{u\in  L^2\big(I;H^1(D)\big)
	\mid u=0 \text{ on } I\times\GD\bigr\}.
\]
Thus, the energy space for the displacement field is
\(\HD(I,D)^d\). For the temperature field, 
we use the anisotropic Sobolev space
\begin{align*}
	W(I,D)
	&:= L^2\big(I;H^1(D)\big)
	\cap H^1\big(I;H^{-1}(D)\big).
\end{align*}
The admissible temperatures under consideration 
then belong to the space
\[
	\WO(I,D) := \bigl\{T\in W(I,D)
	\mid T=0 \text{ on } I\times\GD,\ T=0 \text { in } 
	\{t=0\} \times D\bigr\}.
\]

\subsection{Stochastic setting}
In the stochastic formulation, the solution 
fields are random variables taking values in 
the corresponding deterministic function spaces. 
We use Lebesgue--Bochner spaces to describe their 
integrability with respect to the probability measure.
To this end, let \((\Omega,\Sigma,\mathbb{P})\) be a 
complete probability space, and \(X\) and \(Y\) two 
Hilbert spaces. We then introduce the Lebesgue–Bochner 
space \(\LP(\Omega; X)\) which consists of all strongly 
measurable maps \(u: \Omega\to X\) that satisfy
\[
	\|u\|_{\LP(\Omega; X)} := 
    \left(\int_\Omega\|u(\omega)\|^2_X 
	\mP(\domega)\right)^{1/2} < \infty.
\]
Thus, the expectation of a random field 
\(u\in \LP(\Omega; X)\) is given by
\[
	\mathbb{E}[u] = 
    \int_\Omega u(x,\omega)\,\mP(\domega)
	\in X,
\]
while the two-point covariance function $\cov[u](x,y)$ 
is given by
\begin{equation}\label{eq:cov}
    \cov[u](x,y) = \mathbb E\Big[
    \big(u(x,\cdot)-\mathbb E[u](x)\big)
    \otimes
    \big(u(y,\cdot)- \mathbb E[u](y)\big)
    \Big] \in X\otimes Y.
\end{equation}

\subsection{Governing equations}
We consider a weakly coupled model for the 
thermoelastic body \(D\) subject to a random 
external temperature \(\Tex(\omega)\). The 
external temperature enters the nonlinear heat 
equation through a Robin boundary condition. 
The resulting temperature field \(T\) enters 
the thermoelastic equilibrium equations through 
the temperature-dependent constitutive law. 
The unknowns are the temperature field
\(T \in \LP\big(\Omega; \WO(I,D)\big)\) 
and the displacement field
\(\bu \in \LP\big(\Omega; \HD(I,D)^d\big)\). 
They satisfy the following equations.

\begin{figure}[htbp]
	\centering
	\includegraphics[width=0.5\linewidth]{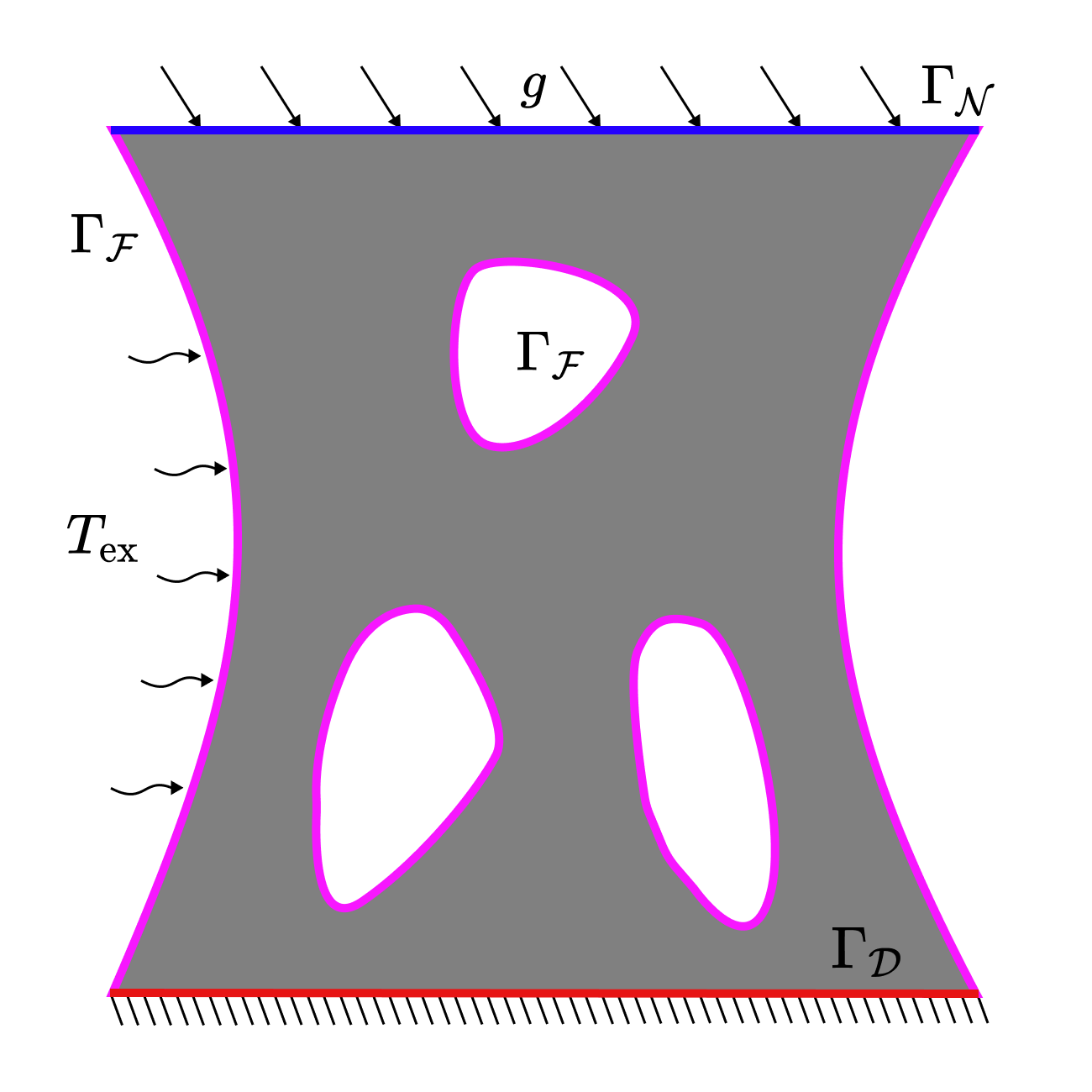}
	\caption{Illustration of the model for the 
    thermoelastic body.}
	\label{fig:model}
\end{figure}

\begin{description}
	\item[\(\bullet\)~\textbf{Heat equation.}] 
	\begin{equation}\label{eq:heat}
		\left\{\,
		\begin{aligned}
			\rho\big(T(\omega)\big)\partial_t T(\omega) 
			- \div\Big(k\big(T(\omega)\big)\bnabla T(\omega)\Big) 
			&= Q &&\text{in~} I\times D, \\[1ex]
			k\big(T(\omega)\big)\bnabla T(\omega)\cdot \bn 
			+ \beta T(\omega) &= \beta\Tex(\omega)
			&&\text{on~} I\times\GR.
		\end{aligned}
		\right.
	\end{equation}
\end{description}
The thermal exchange with the environment 
is taken into account through the Robin boundary 
conditions with the external temperature 
\(\Tex \in \LP\big(\Omega; L^2(I\times\GR)\big)\). 
Additionally, the body is subject to a deterministic 
thermal source \(Q \in L^2(I\times D)\).
\begin{description}
	\item[\(\bullet\)~\textbf{Thermoelasticity equilibrium system.}] 
	\begin{equation}\label{eq:elasticity}
		\left\{
		\begin{aligned}
			-\div\Big(\sigma\big(T(\omega), \bu(\omega)\big)\Big) 
            &= \bf &&\text{in~} I\times D, \\[1ex]
			\sigma\big(T(\omega), \bu(\omega)\big) \bn 
            &= \bg &&\text{on~} I\times \GN, \\[1ex]
			\sigma\big(T(\omega), \bu(\omega)\big) \bn 
            &= \bnull &&\text{on~} I\times \GF,
		\end{aligned}
		\right.
	\end{equation}
\end{description}
where \(\bf\in L^2\big(I; L^2(D)^d\big)\) is the 
body force acting throughout the domain \(D\), and 
\(\bg \in L^2\big(I; L^2(\GN)^d\big)\) is the 
surface traction applied on the boundary part \(\GN\). 
The body is assumed to be fixed on \(\GD\) and free 
on the remaining part \(\GF\). An illustration of 
the model can be found in Figure \ref{fig:model}.

For a.e.\ \(\omega\in\Omega\), we fix the 
realization \(\Tex(\omega)\) of the external 
temperature and formulate both problems for 
this realization. For the sake of convenience
in notation, we omit the dependence of \(T\) and 
\(\bu\) on \(\omega\) in the subsequent formulas. 

The variational formulation of \eqref{eq:heat} 
is to find \(T\in\WO(I,D)\) such that
\begin{equation}\label{eq:var_heat}
    \begin{aligned}
        \int_I\int_D \rho(T)\partial_t T\,S\dx\dt
        &+ \int_I\int_D k(T)\bnabla T\cdot\bnabla S\dx\dt
        + \int_I\int_{\GR}\beta TS\ds\dt \\
        &= \int_I\int_D QS\dx\dt
        + \int_I\int_{\GR}\beta\Tex S\ds\dt
        \quad \forall S\in\HD(I,D).
    \end{aligned}
\end{equation}
Under assumption \eqref{eq:parabolicity_condition},
the variational heat problem \eqref{eq:var_heat}
admits a unique solution, see
\cite[Thm.~8.9]{roubivcek2005nonlinear}. Once \(T\) 
is given, the thermal stress \((T-\Tin)\boldsymbol{B}(T)\)
in \eqref{eq:stress_tensor} is also known. The variational 
formulation of \eqref{eq:elasticity} is then to find 
\(\bu\in\HD(I,D)^d\) such that
\begin{equation}\label{eq:var_elasticity}
    \int_I\int_D \sigma(T,\bu):\varepsilon(\bv)\dx\dt
    = \int_I\int_D \bf\cdot\bv\dx\dt
    + \int_I\int_{\GN}\bg\cdot\bv\ds\dt
    \quad \forall\bv\in\HD(I,D)^d.
\end{equation}
Under the assumption \eqref{eq:ellipticity_condition}, 
the linear problem \eqref{eq:var_elasticity} admits also a 
unique solution, see \cite[Thm.~4.4]{boccardo2013elliptic}. 
For sufficiently regular fields, Green's identities 
yield the equivalence between the variational formulations
\eqref{eq:var_heat} and \eqref{eq:var_elasticity} and 
their respective strong formulations \eqref{eq:heat} 
and \eqref{eq:elasticity}.

\subsection{Shape optimization problem}
For each admissible domain \(D\) and a.e.\
\(\omega\in \Omega\), let \(T_D(\omega)\in\WO(I,D)\) and 
\(\bu_D(\omega) \in\HD(I,D)^d\) denote the solutions of 
\eqref{eq:var_heat} and \eqref{eq:var_elasticity}, respectively. 
We define the squared \(L^2\)-norm of the von Mises stress
for this realization by
\[
	\operatorname{VM}(D,\omega):=
    \Big\|\sigma_{\mathrm{VM}}\big(T_D(\omega),
    \bu_D(\omega)\big)\Big\|_{L^2(I\times D)}^2
    =\frac d2\int_I\int_D
    \sigma_d(T_D,\bu_D):\sigma_d(T_D,\bu_D)\dx\dt, 
\]
where
\[
    \sigma_{\mathrm{VM}}(T,\bu):= 
    \sqrt{\frac{d}{2}\sigma_d(T,\bu):\sigma_d(T,\bu)}
\]
and
\[
   \sigma_d(T,\bu)
    := \sigma(T,\bu)
    - \frac{\operatorname{tr}\sigma(T,\bu)}{d}\boldsymbol I
    = 2\mu(T)\left(
        \varepsilon(\bu)
        - \frac{1}{d}\operatorname{div}(\bu)\boldsymbol I
    \right)
\]
denotes the deviatoric stress tensor.

In order to optimize the thermoelastic body governed 
by the model above, we consider the admissible domain 
\(D\) to be contained in a bounded reference domain 
\(\Dbox\). An optimal shape is a domain of smallest 
volume among those for which the expected von Mises 
functional does not exceed a prescribed threshold 
\(\tau>0\). Thus, the shape optimization problem is 
defined as follows
\begin{equation}\label{eq:opt_problem}
    \underset{D\subset\Dbox}{\text{minimize}}\quad
    \operatorname{Vol}(D)
    \quad\text{subject to}\quad
    \mE[\operatorname{VM}](D)\leq\tau.
\end{equation}
The boundary parts \(\GD\) and \(\GN\) 
are kept fixed throughout the optimization.

\begin{remark}
It should be noted that shape optimization 
problems are often ill-posed. We refer the 
reader to \cite[Sct.~3.1]{allaire2021shape} 
for an instructive example of non-existence 
of solutions. However, even in cases where the 
shape optimization problem lacks a solution, 
there is still a significant practical value in
the optimization procedure. Engineers frequently 
want to develop a component design that is 
better, but also close to the current one 
without necessarily achieving optimality.
\end{remark}

\section{Shape calculus}\label{sct:calculus}
To solve \eqref{eq:opt_problem} numerically, 
we use a gradient-based method. This requires 
the shape derivatives of both the volume objective 
and the expected von Mises constraint. For some
background on shape calculus, see \cite{allaire2021shape,
DEZ,henrot2018shape,sokolowski1992introduction} and 
the references therein.

We shall first recall the concept of shape 
differentiability. Let us consider a vector 
field \(\btheta\in W^{1,\infty}(\Dbox; \mR^d)\) 
such that 
\begin{itemize}
	\item the mapping \((\text{Id} + \btheta)\) 
    diffeomorphically takes the domain \(\Dbox\) 
    onto itself, \item there holds 
    \(\btheta = \bnull\) on \(\GD\cup\GN\).
\end{itemize}
We define the family \(D_{\btheta}\) of domains 
by setting \(D_{\btheta} := (\text{Id}+\btheta)(D)\). 

\begin{definition}[Fr\'echet differentiable shape functional]
	\label{def:shape_deriv} 
	A shape functional \(\F(D)\) is Fr\'echet differentiable 
    at a given domain \(D\) if there exists a continuous linear 
	functional \(\F'(D):  W^{1,\infty}(\Dbox; \mR^d)\to \mR\) 
    such that
	\[
    	\F(D_{\btheta}) = \F(D) + \F'(D)\langle\btheta\rangle 
        + o\bigl(\|\btheta\|_{W^{1,\infty}(\Dbox;\mR^d)}\bigr)
	\]
	for all \(\btheta \in  W^{1,\infty}(\Dbox; \mR^d)\). 
    The linear form \(\F'(D)\langle\cdot\rangle\) is 
    called the shape derivative of \(\F\!\) in \(D\).
\end{definition}

In the context of unconstrained shape optimization, the 
shape derivative is employed to identify a direction 
\(\btheta\) of deformation such that 
\(\F'(D)\langle\btheta\rangle < 0\). 
This direction of deformation serves then as a descent 
direction in a suitable optimization algorithm, allowing 
for the minimization of the objective functional \(\F(D)\). 

For computing the shape derivative, we recall Hadamard's 
structure theorem, see \cite[Proposition~5.9.1]{henrot2018shape}.

\begin{theorem}[Hadamard’s structure theorem]\label{th:hadamard}
	Let $D\subset\Dbox$ be a $C^1$-smooth domain. We 
    suppose that $F : \Dbox \to \mR$ is a differentiable 
    functional in the sense of Definition~\ref{def:shape_deriv}. 
    If $\btheta\cdot\bn = 0l$ on the boundary $\partial D$, 
    then there holds $F'(D)\langle\btheta\rangle = 0$.
\end{theorem}

In the case of a sufficiently regular domain \(D\), we can 
conclude from this theorem that the value of the derivative 
\(F'(D)\langle\btheta\rangle \) depends only on the normal 
component of the vector field \(\btheta\) on the boundary 
\(\partial D\), i.e.
\[
    F'(D)\langle\btheta\rangle = \int_{\partial D} 
    v_D(\btheta\cdot\bn)\ds,
\]
where \(v_D:\partial D\to\mR\) is a scalar field whose 
expression depends on the solutions of the underlying
boundary value problems and the functional form. Thus, 
in the case of an unconstrained optimization problem, a 
descent direction \(\btheta\) to the optimal shape is 
easily obtained by imposing that \(\btheta = -v_D\bn\) 
on \(\partial D\). Consequently, we have
\[
    F'(D)\langle-v_D\bn\rangle = 
    -\int_{\partial D} v_D^2\ds \leq 0.
\]

For the volume functional, the boundary representation 
of the shape derivative follows directly from a change 
of variables and the divergence theorem.

\begin{proposition}\label{prop:vo_deriv}
	The shape derivative of \(\operatorname{Vol}(D)\) is given by
	\[
	\operatorname{Vol}'(D)\langle\btheta\rangle
	= \int_{\GF} \btheta\cdot\bn\ds
	\]
\end{proposition}

To derive the shape derivative of the squared \(L^2\)-norm
of the von Mises stress, we fix a realization \(\Tex(\omega)\) of 
the external temperature and omit the dependence on \(\omega\) 
in the notation below. We apply moreover the adjoint formula 
of \cite[Theorem~3.9]{DHK2026} to arrive at the following
result.

\begin{proposition}\label{prop:vm_deriv}
The shape derivative of \(\operatorname{VM}(D,\cdot)\) 
is given by
	\begin{equation}\label{eq:vm_deriv}
		\begin{aligned}
			\operatorname{VM}'(D,\cdot)\langle\btheta\rangle 
			= \int_I\int_{\GF} \Big(
           \frac{d}{2}\sigma_d(T_D,\bu_D)&:\sigma_d(T_D,\bu_D)
			- \sigma(T_D,\bu_D) : \varepsilon(\bw_D) + \bf\cdot\bw_D  \\[1ex]
			&+ QR_D- \rho(T_D)\partial_t T_D R_D  
			- k(T_D)\bnabla T_D\cdot\bnabla R_D\\[1ex]
			&+\beta\big(\mathcal{H}-\beta/k(T_D)\big)(\Tex - T_D)
			R_D\Big)\big(\btheta\cdot\bn\big)\ds\dt.
		\end{aligned}
	\end{equation}
	Herein, \( T_D \in \WO(I,D)\) is the solution 
	of \eqref{eq:var_heat} and \(\bu_D\in \HD(I,D)^d\) is the solution 
	of \eqref{eq:var_elasticity}, \(\bw_D\in \HD(I,D)^d\) satisfies 
	\begin{equation*}
		\left\{\;
		\begin{aligned}
			-\div\big(\mC(T_D):\varepsilon(\bw_D)\big) &= - 2d\div\big(\mu(T_D)
			\sigma_d(T_D, \bu_D)\big)&&\text{in}\quad  (0,\tf)\times D, \\[1ex]
			\big(\mC(T_D):\varepsilon(\bw_D)\big)\bn &= 2d\mu(T_D)
			\sigma_d(T_D, \bu_D) \bn &&\text{on}\quad  (0,\tf)\times \GR,
		\end{aligned}
		\right.
	\end{equation*}
	while \(R_D\in W(I,D)\) satisfies 
	\begin{equation*}
		\left\{\;
		\begin{aligned}
			\rho(T_D)\partial_t R_D+\div\big(k(T_D) \bnabla R_D\big) 
			- k'(T_D)\bnabla T_D\cdot\bnabla R_D
			&= \widetilde{Q}&&\text{in}\quad (0,\tf)\times D, \\[1ex]
			\big(k(T_D) \bnabla R_{D}\big)\cdot \bn + \beta R_D &=  0
			&&\text{on}\quad (0,\tf)\times\GR, \\[1ex]
			R_{D} &= 0 &&\text{on}\quad (0,\tf)\times\GD,\\[1ex]
			R_{D} &= 0 &&\text{in}\quad \{t=\tf\}\times D.
		\end{aligned}
		\right.
	\end{equation*}
	The source term \(\widetilde{Q}\) in the system above is given by
	\[
	\widetilde{Q}
	= \bigl(\sigma^\ast(T_D,\bu_D)+\boldsymbol{B}(T_D)\bigr)
	:\varepsilon(\bw_D)
	- d\sigma_d^\ast(T_D,\bu_D):\sigma_d(T_D,\bu_D),
	\]
	where
	\begin{align*}
		\sigma^\ast(T_D,\bu_D)
		&:= \mC'(T_D):\varepsilon(\bu_D)
		+ T_D\boldsymbol{B}'(T_D), \\[1ex]
		\sigma_d^\ast(T_D,\bu_D)
        &:= 2\mu'(T_D)\left(
        \varepsilon(\bu_D)
        -\frac{1}{d}\div(\bu_D)\boldsymbol{I}
        \right).
	\end{align*}
\end{proposition}

\begin{proof}
	The result follows from \cite[Theorem~3.9]{DHK2026}
	by taking 
    \[
        f_D = \frac{d}{2}
        \sigma_d(T_D,\bu_D):\sigma_d(T_D,\bu_D).
    \]
\end{proof}

We are now in the position to express the shape derivative 
of \(\mE[\operatorname{VM}](D)\) in terms of the shape 
derivative for each realization.

\begin{proposition}\label{prop:exp_vm_deriv}
	The shape derivative of \(\mE[\operatorname{VM}](D)\)
	is given by
	\begin{equation}\label{eq:exp_vm_deriv}
		\big(\mE[\operatorname{VM}]\big)'(D)\langle\btheta\rangle
		=\mE[\operatorname{VM}'](D)\langle\btheta\rangle.
	\end{equation}
\end{proposition}

\begin{proof}
    Since the expectation operator is bounded and linear, 
    we may interchange shape differentiation
    and integration with respect to \(\omega\).
\end{proof}

\section{Parametric reformulation}\label{sct:uq}
To compute the expected constraint and its shape 
derivative numerically, we represent the random 
external temperature by a truncated Karhunen--Lo\`eve 
expansion. After rescaling its coefficients, we 
write the external temperature as a function of the 
high-dimensional parameter \(\by\in[-1/2,1/2]^M\).
We then reformulate the governing equations and the 
shape optimization problem in terms of \(\by\) and 
express both quantities as integrals over the 
parameter domain.

\subsection{Karhunen--Loève expansion} 
We next define the framework in which we model 
the uncertainty. We consider a random field 
\(\Tex\in\LP\big(\Omega;L^2(I\times\GR)\big)\). 
The covariance operator \(\mathcal C_{\Tex}
\colon L^2(I\times\GR) \to L^2(I\times\GR)\) 
associated with \(\Tex\) is given by 
\begin{equation}\label{eq:cov_operator}
	\mathcal C_{\Tex}\langle S\rangle(t,\bx)
	:= \int_I\int_{\GR}
	\operatorname{Cov}[\Tex](t,\bx;t',\bx')\,
	S(t',\bx')\,\ds'\dt',
\end{equation}
where \(\operatorname{Cov}[\Tex](t,\bx;t',\by)\) 
is defined in \eqref{eq:cov}.

The covariance operator \(\mathcal C_{\Tex}\) 
defined in \eqref{eq:cov_operator} is compact, 
self-adjoint, and nonnegative. The spectral 
theorem therefore yields the following 
decomposition
\begin{equation}\label{eq:mercer}
	\mathcal C_{\Tex}\langle S\rangle
	= \sum_{k=1}^{\infty}
	\lambda_k\langle S,\phi_k\rangle_{L^2(I\times\GR)}\phi_k
	\quad\forall S\in L^2(I\times\GR),
\end{equation}
where \(\{\phi_k\}\) are orthonormal 
eigenfunctions in \(L^2(I\times\GR)\) and the sequence 
\(\lambda_1\geq\lambda_2\geq\cdots\geq 0\) are 
eigenvalues satisfying
\[
	\mathcal C_{\Tex}\langle\phi_k\rangle=\lambda_k\phi_k
	\quad\forall k=1,2,\dots.
\]

By means of the decomposition \eqref{eq:mercer}, the 
random field \(\Tex\) admits the Karhunen--Lo\`eve 
expansion
\begin{equation}\label{eq:KL_raw}
	\Tex(t,\bx,\omega)= \mE[\Tex](t,\bx)
	+ \sum_{k=1}^{\infty}\sqrt{\lambda_k}\,
	\phi_k(t,\bx)X_k(\omega),
\end{equation}
where
\[
	X_k(\omega):= \frac{1}{\sqrt{\lambda_k}}
	\bigl\langle \Tex(\omega)-\mE[\Tex],\phi_k
	\bigr\rangle_{L^2(I\times\GR)}.
\]

In the rest of the article, we make the following 
assumptions on the Karhunen--Lo\`eve expansion 
\eqref{eq:KL_raw}.
\begin{itemize}
	\item The random variables \(\{X_k\}\) are independent
    and follow the uniform distribution on
    \([-\sqrt{3},\sqrt{3}]\). For each \(k\), we have 
    \(\mathbb E[X_k]=0\) and \(\mathbb E[X_k^2]=1\).
	For \(k\neq\ell\), the independence yields
	\(\mathbb E[X_kX_\ell]=\mathbb E[X_k]\mathbb E[X_\ell]=0\)
	and hence
	\[
	\langle X_k,X_\ell\rangle_{\LP(\Omega)}
	= \mathbb E[X_kX_\ell] = \delta_{k\ell},
	\]
	so that \(\{X_k\}\) is an orthonormal system in
	\(\LP(\Omega)\).
	
	\item The sequence \(\{\gamma_k\}\), defined by
	\begin{equation}\label{eq:gamma_kl}
    	\gamma_k :=
    	\bigl\|2\sqrt{3\lambda_k}\,\phi_k
    	\bigr\|_{L^2((0,\tf)\times\GR)},
	\end{equation}
	belongs to \(\ell^p(\mathbb N)\) for some $p>1$. This ensures 
    convergence of the series \eqref{eq:KL_raw} with respect
    to \(L^2(I\times\GR)\), uniformly over the parameter 
    values, and allows us to control the truncation error.
	
	\item The mean in the expansion \eqref{eq:KL_raw} is the 
    prescribed deterministic external temperature \(\mE[\Tex]
    :=\overline{\Tex} \in L^2(I\times\GR)\). 
\end{itemize}

We truncate the Karhunen--Lo\`eve expansion after \(M\) 
terms and rescale the random variables by setting 
\(Y_k:=X_k/(2\sqrt{3})\). This gives the affine 
parametrization
\begin{equation}\label{eq:tKL}
\begin{aligned}
    &\Tex(t,\bx,\by)
	\approx \overline{\Tex}(t,\bx)
	+ \sum_{k=1}^{M} 2\sqrt{3\lambda_k}\,\phi_k(t,\bx)y_k,\\
	&\hspace*{2cm}\text{where}\quad
	\by=(y_1,\dots,y_M)\in\square:=[-1/2,1/2]^M.
\end{aligned}
\end{equation}
The parameter domain \(\square\) is equipped with 
the push-forward measure 
\(\mathbb P_{\mathbf Y}:=\mathbb P\circ\mathbf Y^{-1}\),
where \(\mathbf Y=(Y_1,\dots,Y_M)\). Since \(Y_k\) 
are independent and uniform in \([-1/2,1/2]\), 
\(\mathbb P_{\mathbf Y}\) is the uniform probability 
measure in \(\square\).

\subsection{Parametric shape optimization problem}
In what follows, \(\Tex(\by)\) is given via the 
truncated Karhunen--Lo\`eve expansion on the 
right-hand side of \eqref{eq:tKL}. For each 
admissible domain \(D\) and each \(\by\in\square\), 
let \(T(\by)\in\WO(I,D)\) and \(\bu(\by)\in\HD(I,D)^d\) 
denote the solutions of \eqref{eq:var_heat} and 
\eqref{eq:var_elasticity}, respectively, with 
external temperature \(\Tex(\by)\). The 
corresponding governing equations take the 
parametric form
\begin{equation}\label{eq:param_heat}
    \left\{
    \begin{aligned}
        \rho\big(T(\by)\big)\partial_t T(\by)
        - \div\Big(k\big(T(\by)\big)\bnabla T(\by)\Big)
        &= Q &&\text{in~} I\times D, \\[1ex]
        k\big(T(\by)\big)\bnabla T(\by)\cdot\bn
        + \beta T(\by)
        &= \beta\Tex(\by) &&\text{on~} I\times\GR,
    \end{aligned}
    \right.
\end{equation}
while the displacement satisfies
\begin{equation}\label{eq:param_elasticity}
    \left\{
    \begin{aligned}
        -\div\Big(\sigma\big(T(\by),\bu(\by)\big)\Big)
        &= \bf &&\text{in~} I\times D, \\[1ex]
        \sigma\big(T(\by),\bu(\by)\big)\bn
        &= \bg &&\text{on~} I\times\GN, \\[1ex]
        \sigma\big(T(\by),\bu(\by)\big)\bn
        &= \bnull &&\text{on~} I\times\GF.
    \end{aligned}
    \right.
\end{equation}

We next reformulate the shape optimization 
problem \eqref{eq:opt_problem} by using the 
truncated parameterization. To this end, let 
\(\operatorname{VM}(D,\by)\) denote the von 
Mises functional evaluated at \(T_D(\by)\)
and \(\bu_D(\by)\), then the expected shape 
functional is defined as the high-dimensional
integral
\[
    \mE_M[\operatorname{VM}](D)
    := \int_{\square}\operatorname{VM}(D,\by)\,
    \mathrm{d}\by.
\]
The resulting optimization problem is
\begin{equation}\label{eq:param_opt_problem}
    \underset{D\subset\Dbox}{\text{minimize}}\quad
    \operatorname{Vol}(D)
    \quad\text{subject to}\quad
    \mE_M[\operatorname{VM}](D)\leq\tau.
\end{equation}

The shape derivative formulas carry over 
to the parametric setting. The derivative 
of \(\operatorname{Vol}(D)\) is given by 
Proposition~\ref{prop:vo_deriv}. For a 
fixed \(\by\), the derivative 
\(\operatorname{VM}'(D,\by)\) is given by 
Proposition~\ref{prop:vm_deriv}, with the 
state and adjoint variables computed for 
the external temperature \(\Tex(\by)\).
Under the corresponding differentiability 
and integrability assumptions, the analogue 
of Proposition~\ref{prop:exp_vm_deriv} reads
\[
    \bigl(\mE_M[\operatorname{VM}]\bigr)'(D)\langle\btheta\rangle
    = \mE_M[\operatorname{VM}'](D)\langle\btheta\rangle.
\]

\begin{remark}
    The parametric formulation also applies to other
    affine representations of \(\Tex\) of the form
    \eqref{eq:tKL}. The integrals over \(\square\) are taken
    with respect to the joint law of the parameters.
\end{remark}

The parametrization allows us to approximate 
the expected constraint and its shape derivative 
over the parameter domain \(\square\) by using 
numerical integration methods such as Monte Carlo, 
quasi-Monte Carlo, and sparse-grid quadrature. The 
error analysis of quadrature rules that exploit mixed 
smoothness in the parameter $\by$ relies on the 
parametric regularity of the integrands. Our hypothesis 
is that both integrands depend analytically on \(\by\) 
and that there exists a constant \(C>0\) independent 
of the truncation length \(M\), \(\by\in\square\), and 
\(\boldsymbol\nu\in\mathbb N_0^M\), such that
\begin{equation}\label{eq:parametric_regularity}
    \bigl|\partial_{\by}^{\boldsymbol\nu}
    \operatorname{VM}(D,\by)\bigr|
    \leq C^{|\boldsymbol\nu|}|\boldsymbol\nu|!
    \boldsymbol\gamma^{\boldsymbol\nu}
    \quad\text{and}\quad
    \bigl\|\partial_{\by}^{\boldsymbol\nu}
    \operatorname{VM}'(D,\by)
    \bigr\|_{W^{1,\infty}(\Dbox;\mR^d)^\ast}
    \leq C^{|\boldsymbol\nu|}|\boldsymbol\nu|!
    \boldsymbol\gamma^{\boldsymbol\nu},
\end{equation}
where \(\boldsymbol\gamma^{\boldsymbol\nu}
=\prod_{k=1}^{M}\gamma_k^{\nu_k}\), with the 
weights defined in \eqref{eq:gamma_kl}.

\begin{remark}
    A proof of \eqref{eq:parametric_regularity} 
    for the present thermoelastic model would 
    require a separate study. To obtain estimates 
    of this form, one may apply the implicit 
    mapping theorem \cite[Thm.~2.1]{HSS2024} 
    to the parametric state and adjoint state 
    equations. For analogous estimates in linear 
    elasticity, we refer to \cite[Sct.~3]{HKS2024}.
\end{remark}

\section{Numerical realization}\label{sct:num}
In our numerical experiments, we consider a 
structure exposed to a high random external 
temperature. We first compare quadrature 
rules for approximating the expected von Mises 
functional and its shape derivative on the initial 
domain. We then use these quadrature rules in our 
shape optimization algorithm which is based on the 
level-set method to minimize the volume subject 
to the prescribed constraint on the expected 
functional. 

\subsection{Computational model}
\begin{figure}[htbp]
    \centering
    \includegraphics[width=0.6\linewidth]{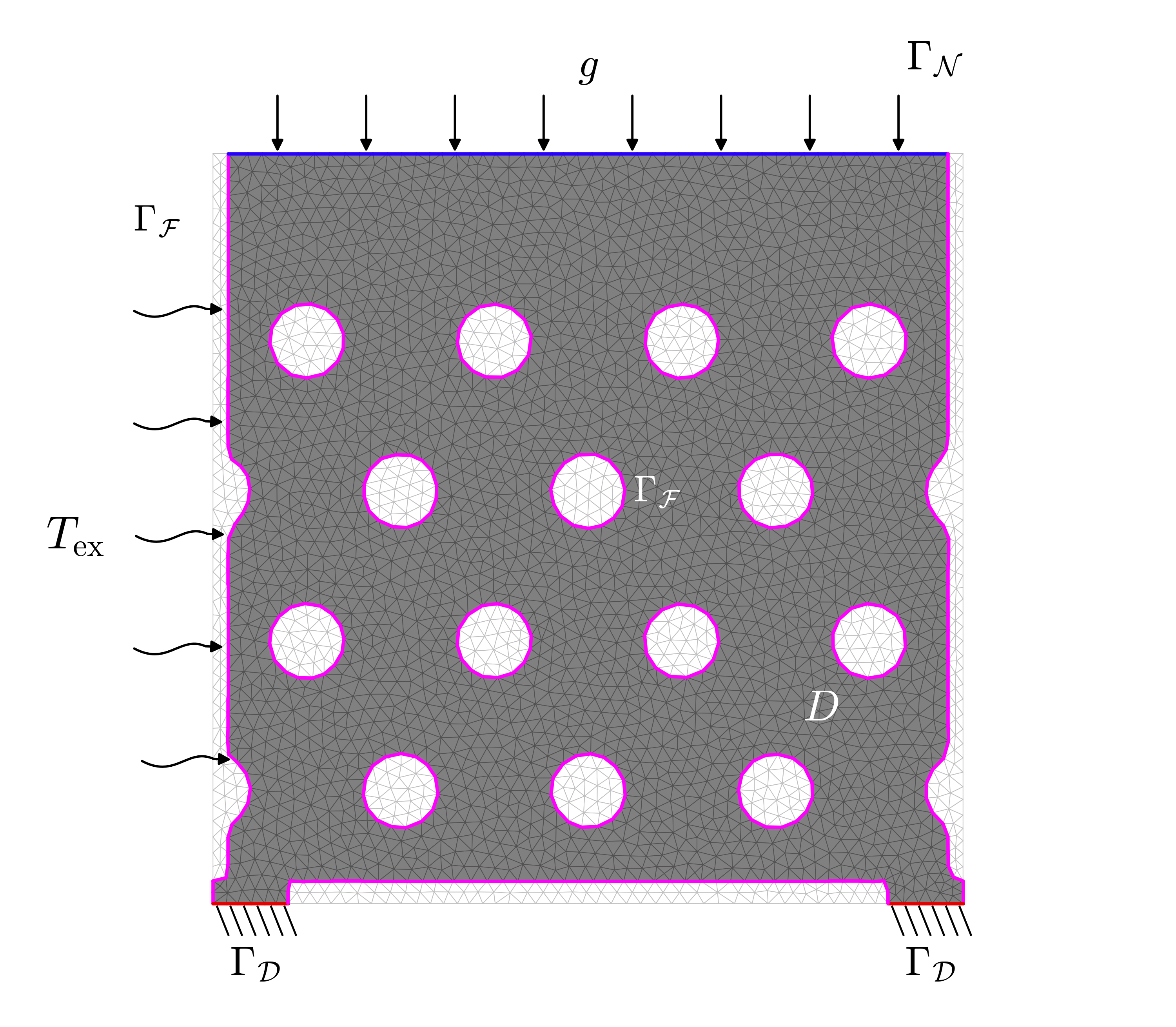}
    \caption{Initial numerical configuration.}
    \label{fig:num_model}
\end{figure}

We consider a bridge-type structure in a square
\(\Dbox=(0,1\,\mathrm{cm})^2\). The structure is 
clamped on two segments \(\GD\) near the bottom
corners. A traction is applied on \(\GN\) along 
the upper edge, and the remaining boundary \(\GF\) 
is traction-free. The temperature is prescribed on 
\(\GD\), and heat exchange with the environment 
takes place on \(\GR=\GN\cup\GF\). The initial 
spatial mesh, the boundary conditions and \(\Dbox\) 
are shown in Figure~\ref{fig:num_model}.

We discretize the state and adjoint state equations
in space using FreeFem++~\cite{hecht2012new}. We use 
continuous piecewise affine finite elements on a triangular 
mesh, i.e., \(\mathcal{P}_1\) elements for the temperature 
and \([\mathcal{P}_1]^2\) elements for the displacement. 
The corresponding adjoint variables are computed with 
respect to the same finite element spaces. The mesh is 
dynamically adapted to the current geometry during the 
optimization, where \(h_{\min}=0.01\,\mathrm{cm}\) and 
\(h_{\max}=0.02\,\mathrm{cm}\).

We take \(\tf=4\,\mathrm{s}\) and divide the time
interval into \(80\) uniform subintervals of size
\(0.05\,\mathrm{s}\). The heat equation is discretized
in time by means of the implicit midpoint scheme. At 
each time step, we solve the nonlinear problem by a 
fixed-point iteration, evaluating the temperature-dependent 
coefficients at the temporal midpoint using the previous 
iterate. As a stopping criterion, we use a tolerance 
of \(10^{-6}\) for the \(L^2(D)\)-norm of the difference
between iterates. We then compute the displacement by 
solving the linear quasi-static elasticity problem 
with the updated temperature.

The material laws we consider are those of the GH4099 
superalloy which follow those in \cite{DHK2026}
and \cite{tang2023topology}. The parameters are given 
in Table~\ref{tab:material}. The body force and the 
internal heat source are set to zero: \(\bf=\boldsymbol{0}\) 
and \(Q=0\). We apply the traction \(\bg=(0,-0.25)\,\mathrm{GPa}\) 
on \(\GN\). The initial temperature and the temperature 
prescribed on \(\GD\) are \(\Tin=0\,^\circ\mathrm{C}\). 
On \(\GR\), we take the heat transfer coefficient 
\(\beta=5000\,\mathrm{W\,m^{-2}\,K^{-1}}\) to model strong
heat exchange between the structure and its surroundings.

\begin{table}[htbp]
    \centering
    \begin{tabular}{lll}
        \hline
        Parameter & Value & Unit \\
        \hline
        \(\widetilde\rho\)
            & \(8190\) & \(\mathrm{kg\,m^{-3}}\) \\
        \(\nu\)
            & \(0.3\) & \(1\) \\
        \(\widetilde C(T)\)
            & \(429.46 + 0.277T - 1.6687\cdot10^{-6}T^2\)
            & \(\mathrm{J\,kg^{-1}\,K^{-1}}\) \\
        \(k(T)\)
            & \(8.7245 + 0.0183T + 3.14\cdot10^{-7}T^2\)
            & \(\mathrm{W\,m^{-1}\,K^{-1}}\) \\
        \(E(T)\)
            & \(217.3966 + 0.0223T - 1.3741\cdot10^{-4}T^2\)
            & \(\mathrm{GPa}\) \\
        \(\alpha(T)\)
            & \(11.96\cdot10^{-6} + 1.4\cdot10^{-9}T
               + 3.48\cdot10^{-12}T^2\)
            & \(\mathrm{K^{-1}}\) \\
        \hline
    \end{tabular}
    \caption{Material parameters of the GH4099 superalloy.}
    \label{tab:material}
\end{table}

\subsection{Random model}
We model the external temperature by a heat wave 
that deterministically travels upwards in the $x_2$-direction 
through \(\Dbox\) and that is randomly perturbed in time
and in the $x_1$-direction, i.e., 
\begin{equation}\label{eq:Tex}
    \Tex(t,\bx,\by)
    := W(t,x_2)\bigl(T_{\mathrm{peak}}
    +\kappa N(t,x_1,\by)\bigr),
\end{equation}
where $\bx = (x_1,x_2)\in\Dbox$, $\by\in\square:=\big[-1/2,
1/2\big]^M$, and
\[
    W(t,x_2):= \max\left\{0,\sin\!\left(\pi
        \left(\frac{2t}{\tf}-x_2\right)\right)\right\}.
\]
We take \(T_{\mathrm{peak}}=1000\,^\circ\mathrm{C}\) 
and note that the mean external temperature is given by
\(\mE[\Tex] = T_{\mathrm{peak}}W\), provided that the
random perturbation $N$ is centered.

We model the random perturbation field $N$ by the 
Karhunen--Lo\`eve expansion of a bounded and centered 
random field with separable two-point covariance
\[
    C(t,x_1;t',x_1')
    := K\!\left(\frac{|x_1-x_1'|}{\ell_s}\right)
      K\!\left(\frac{|t-t'|}{\ell_t}\right),
\]
where \(K\) is the Mat\'ern kernel of order \(5/2\), i.e.,
\[
    K(r):=\left(1+\sqrt{5}\,r+\frac{5}{3}r^2\right)
         \exp\big(-\sqrt{5}\,r\big).
\]
The correlation lengths are \(\ell_s=0.15\,\mathrm{cm}\) 
and \(\ell_t=2\,\mathrm{s}\). To compute the Karhunen--Lo\`eve 
expansion, we solve the spatial and temporal covariance 
eigenvalue problems
\begin{equation}\label{eq:kl_eigenproblems}
    \begin{aligned}
        \int_{\Dbox}K\!\left(\frac{|x_1-x_1'|}{\ell_s}\right)
        \phi_i^s(x_1')\,\mathrm{d}\bx'
        &= \lambda_i^s\phi_i^s(x_1), \\[1ex] 
        \int_I K\!\left(\frac{|t-t'|}{\ell_t}\right)
        \phi_j^t(t')\,\mathrm{d}t'
        &= \lambda_j^t\phi_j^t(t).
    \end{aligned}
\end{equation}
The resulting Karhunen--Lo\`eve expansion is thus
\[
    N(t,x_1,\by)\approx N_M(t,x_1,\by)
    = 2\sum_{i=1}^{M_s}\sum_{j=1}^{M_t}
        \sqrt{3\lambda_i^s\lambda_j^t}\,
        \phi_i^s(x_1)\phi_j^t(t)\,
        y_{(i-1)M_t+j}.
\]

To solve the eigenvalue problems \eqref{eq:kl_eigenproblems} 
numerically, we discretize these problems by using piecewise 
linear finite elements on the initial triangulation of \(\Dbox\)
and on the time grid. We then apply pivoted Cholesky factorizations 
to the covariance kernels as proposed in \cite[Sct.~3.2]{harbrecht2015efficient}. 
With a relative tolerance \(10^{-3}\) of the trace error, we obtain 
\(M_s=19\) spatial and \(M_t=7\) temporal modes, resulting thus
in an $M = M_s M_t = 133$ dimensional parameter space $\square$. The 
amplitude $\kappa$ of the random perturbation is finally chosen to 
be \(\kappa=300\,^\circ\mathrm{C}\) such that the relative noise level 
in \eqref{eq:Tex} is approximately \(50\%\). 

\subsection{Level-set method}
To represent the domain during the optimization process, we 
use the level-set method, originally introduced for front 
tracking in \cite{osher1988fronts} and adapted to shape 
and topology optimization in \cite{allaire2004structural}. 
The domain \(D\subset\Dbox\) is represented by a level-set 
function \(\phi\colon\Dbox\to\mR\) such that
\[
    \begin{cases}
        \phi(\bx)<0 & \text{if } \bx\in D,\\
        \phi(\bx)=0 & \text{if } \bx\in\partial D\cap\Dbox,\\
        \phi(\bx)>0 & \text{if } \bx\in\Dbox\setminus\overline D.
    \end{cases}
\]
Starting from an initial level-set function \(\phi_0=\phi_{\mathrm{in}}\),
we update the domain by solving the Hamilton--Jacobi equation
\[
    \begin{cases}
        \partial_\iota\phi+\btheta_n\cdot\nabla\phi=0
            & \text{in } (0,1)\times\Dbox,\\
        \phi(0,\cdot)=\phi_n & \text{in } \Dbox,
    \end{cases}
\]
where \(\iota\) denotes the advection time and \(\btheta_n\)
is the velocity field at iteration \(n\). 

We compute the velocity field by applying the null-space 
algorithm proposed in \cite{feppon2020null}. The algorithm 
projects the descent direction for the objective functional 
onto the null space of the shape derivative of the active 
constraint. We moreover use the implementation of Dapogny 
and Feppon\footnote{\url{https://github.com/dapogny/sotuto}} 
for the mesh evolution, see~\cite{CRMATH_2023__361_G8_1267_0}.

\subsection{Shape optimization for fixed realizations}
\begin{figure}[hbt]
    \centering
    \begin{minipage}[t]{0.31\linewidth}
        \centering
        \includegraphics[width=0.98\linewidth]{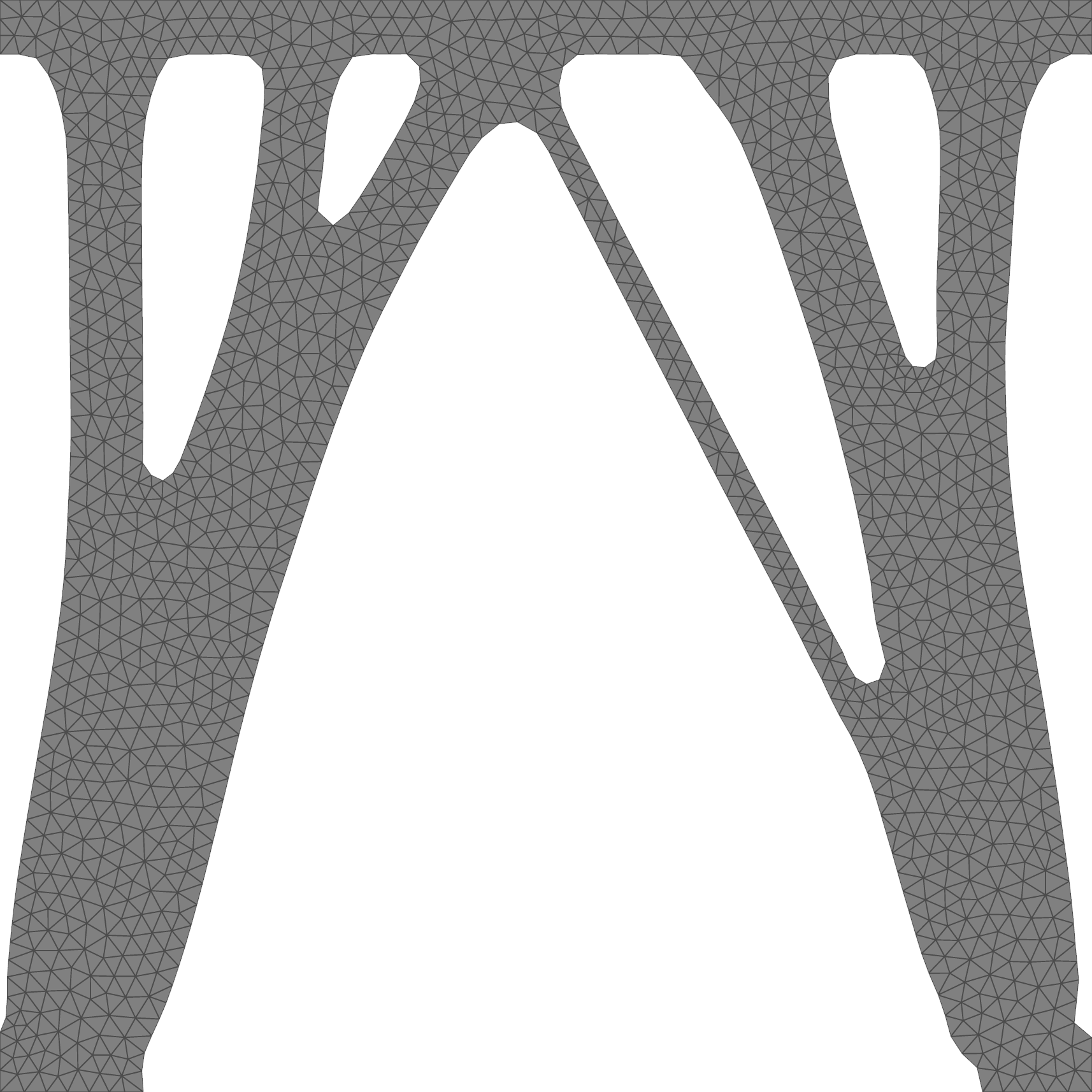}\\[0.5ex]
        \includegraphics[width=0.31\linewidth]{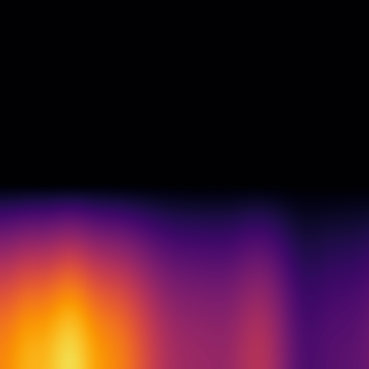}\hfill
        \includegraphics[width=0.31\linewidth]{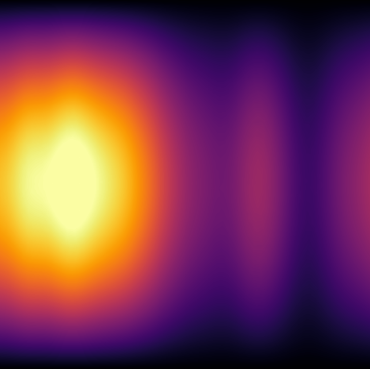}\hfill
        \includegraphics[width=0.31\linewidth]{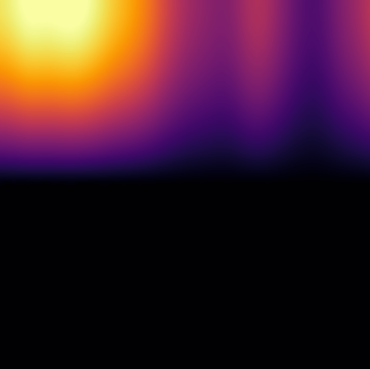}\\[1ex]
        {\small (a) Sample \(\by_1^\ast\)}
    \end{minipage}
    \hfill
        \begin{minipage}[t]{0.31\linewidth}
        \centering
        \includegraphics[width=0.98\linewidth]{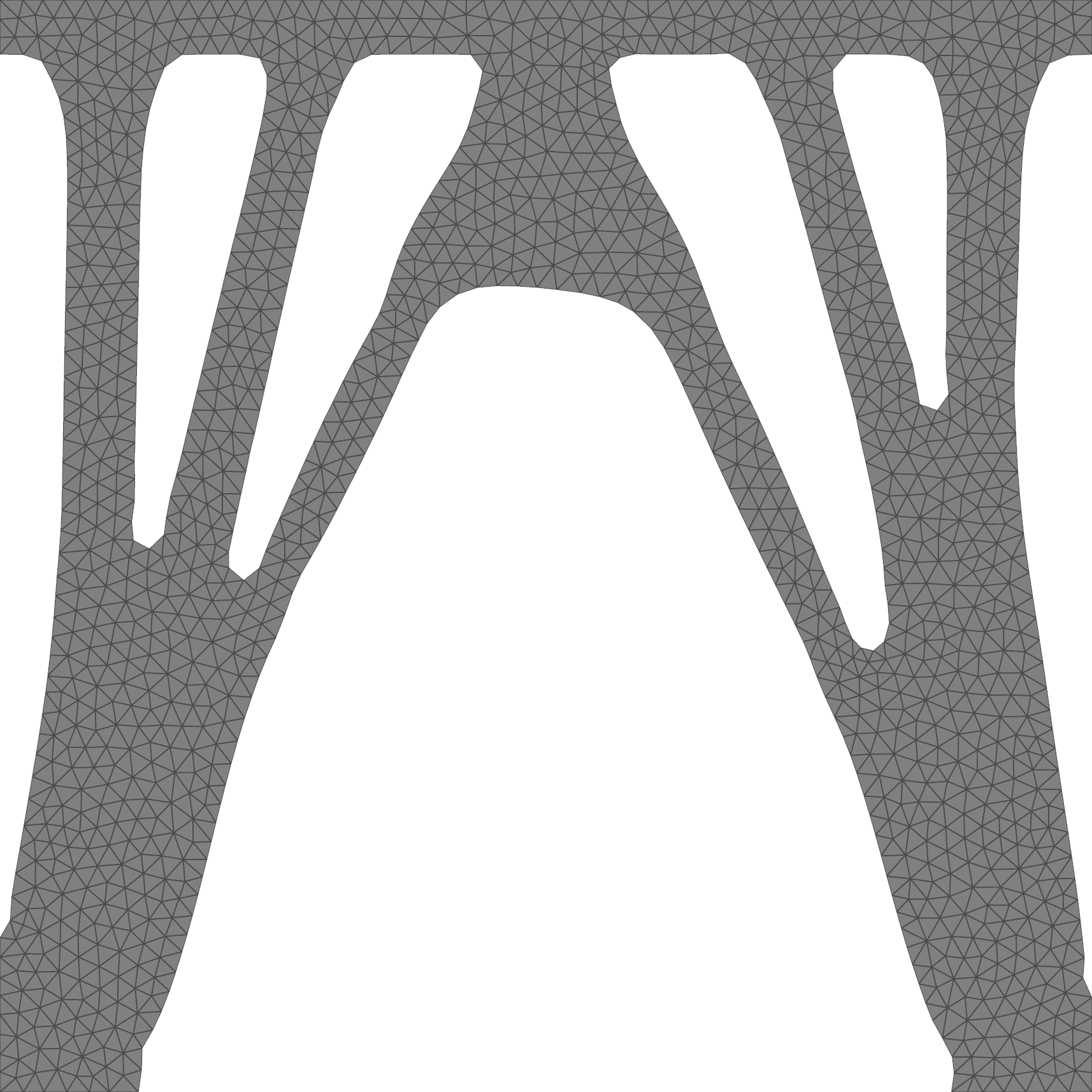}\\[0.5ex]
        \includegraphics[width=0.31\linewidth]{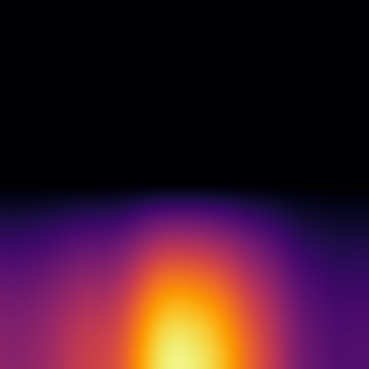}\hfill
        \includegraphics[width=0.31\linewidth]{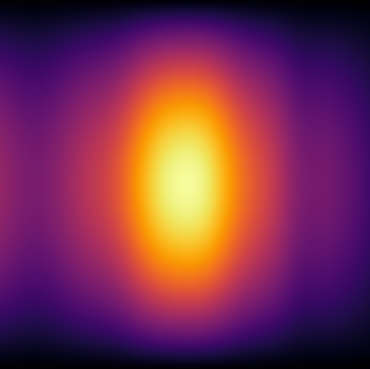}\hfill
        \includegraphics[width=0.31\linewidth]{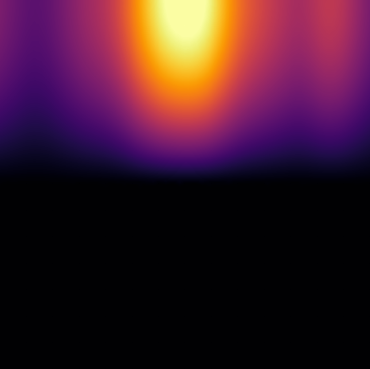}\\[1ex]
        {\small (b) Sample \(\by_2^\ast\)}
    \end{minipage}
    \hfill
    \begin{minipage}[t]{0.31\linewidth}
        \centering
        \includegraphics[width=0.98\linewidth]{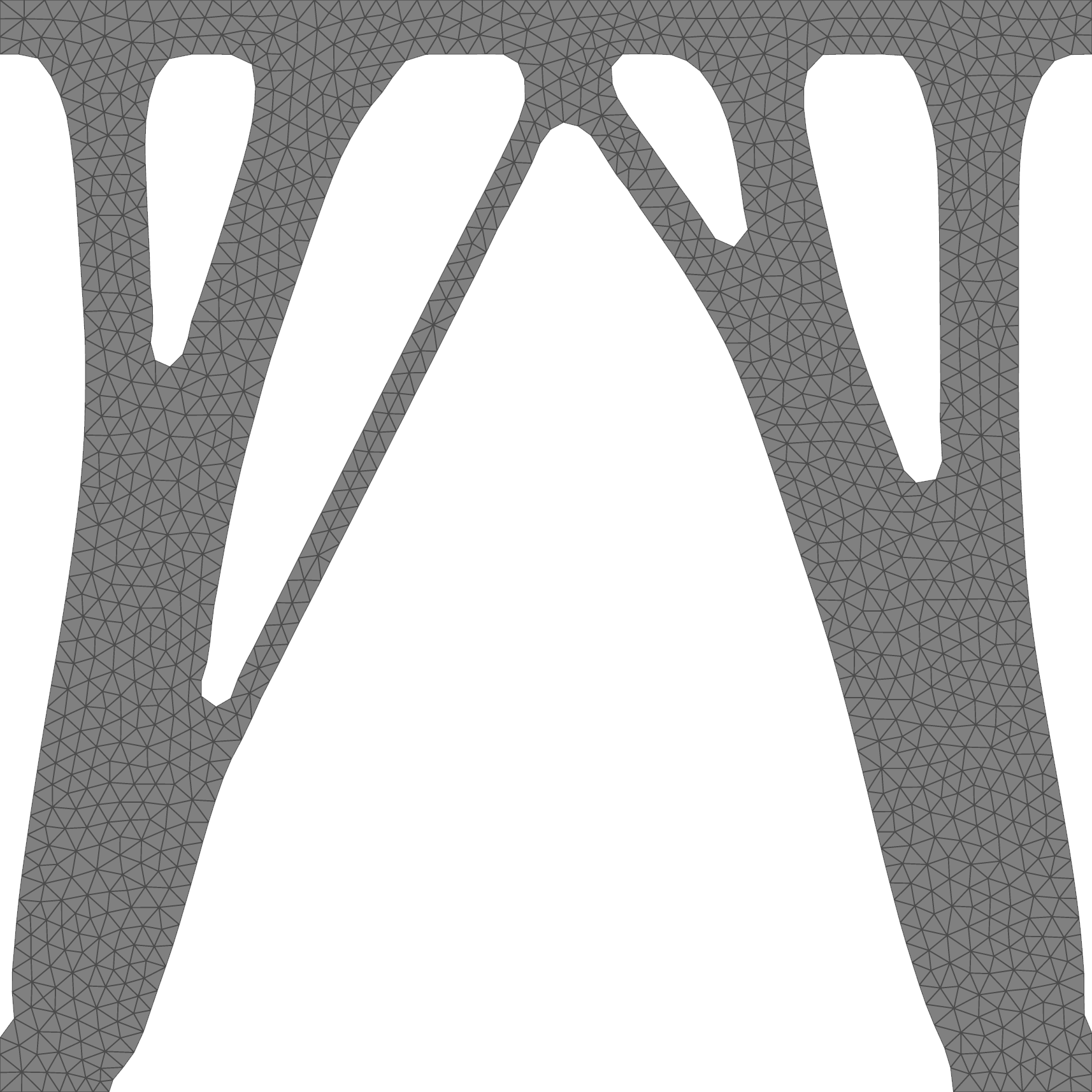}\\[0.5ex]
        \includegraphics[width=0.31\linewidth]{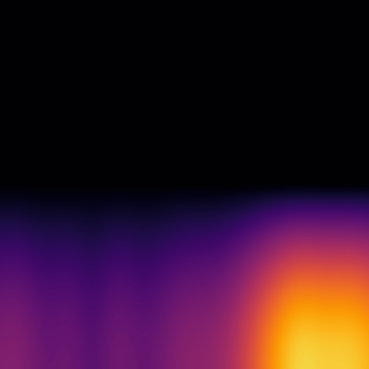}\hfill
        \includegraphics[width=0.31\linewidth]{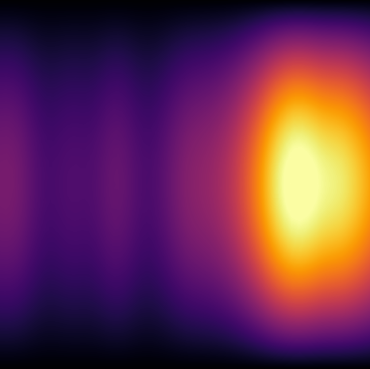}\hfill
        \includegraphics[width=0.31\linewidth]{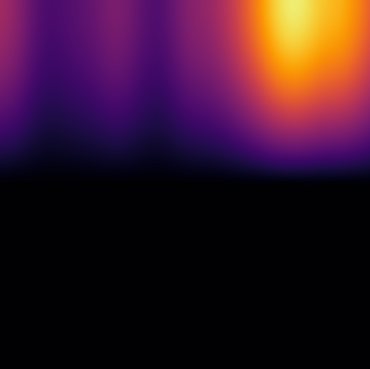}\\[1ex]
        {\small (c) Sample \(\by_3^\ast\)}
    \end{minipage}
    \includegraphics[width=0.48\linewidth]{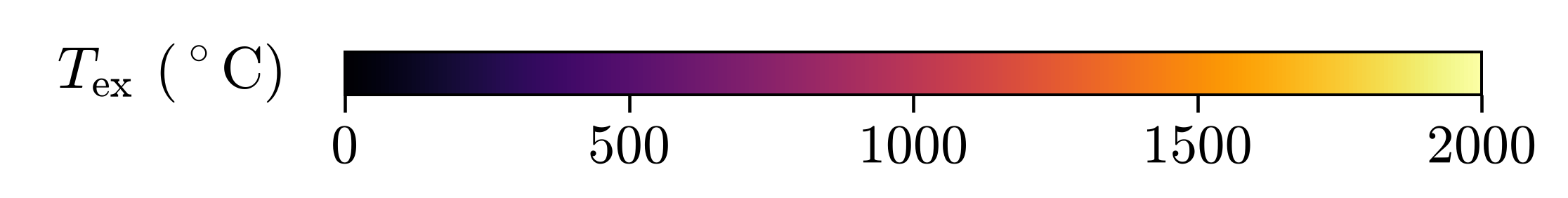}
    \caption{Optimized shapes (top) and corresponding external temperature
    snapshots (bottom) at time \(t=1\,\mathrm{s}\), \(t=2\,\mathrm{s}\), and
    \(t=3\,\mathrm{s}\) (from left to right within each panel) for the three
    realizations \(\by_i^\ast\), \(i=1,2,3\).}
    \label{fig:samples_shapes}
\end{figure}

\begin{figure}[hbt]
    \centering
    \includegraphics[width=\linewidth]{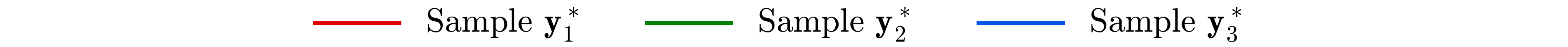}\\[0.5ex]
    \includegraphics[width=0.49\linewidth]{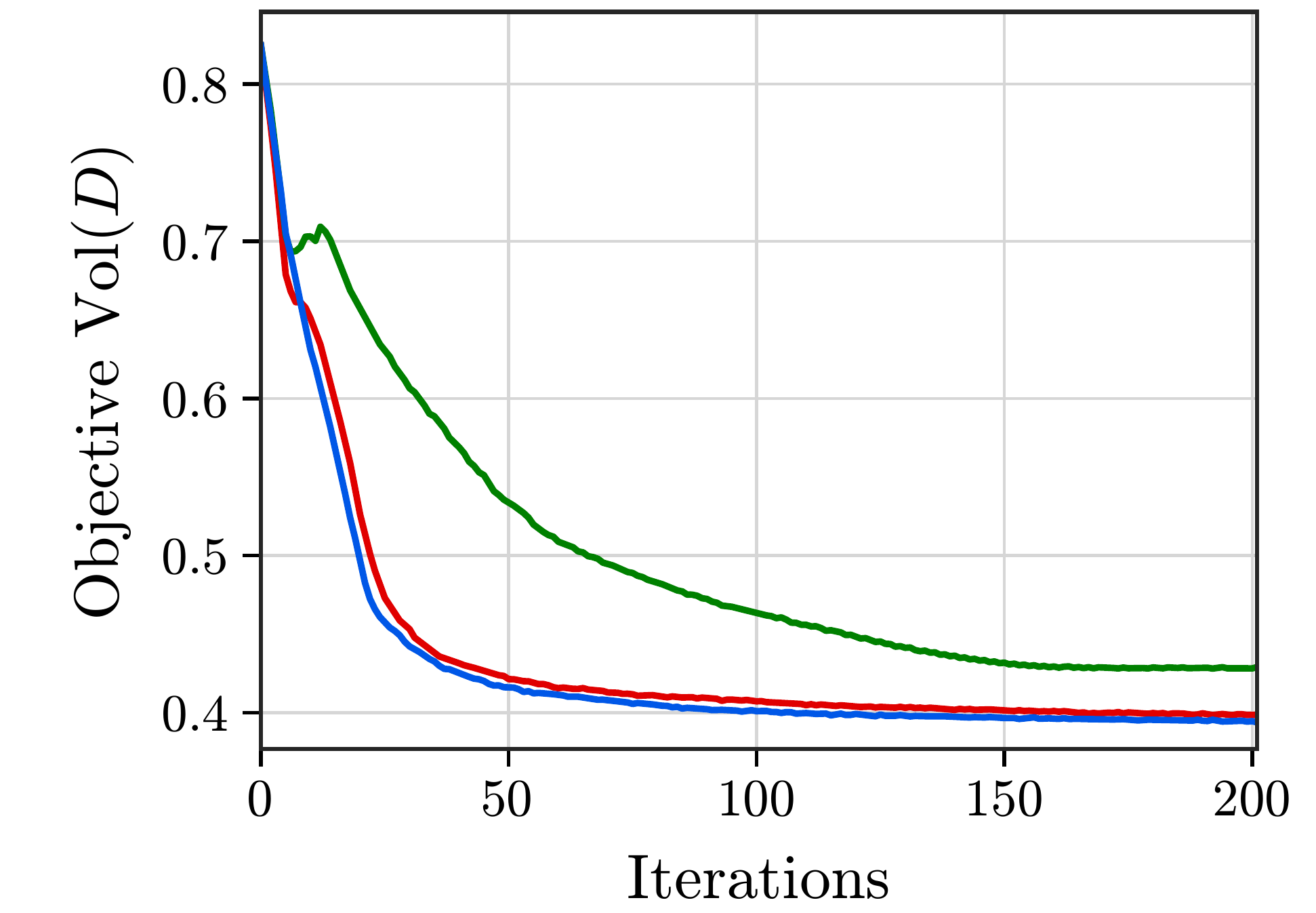}\hfill
    \includegraphics[width=0.49\linewidth]{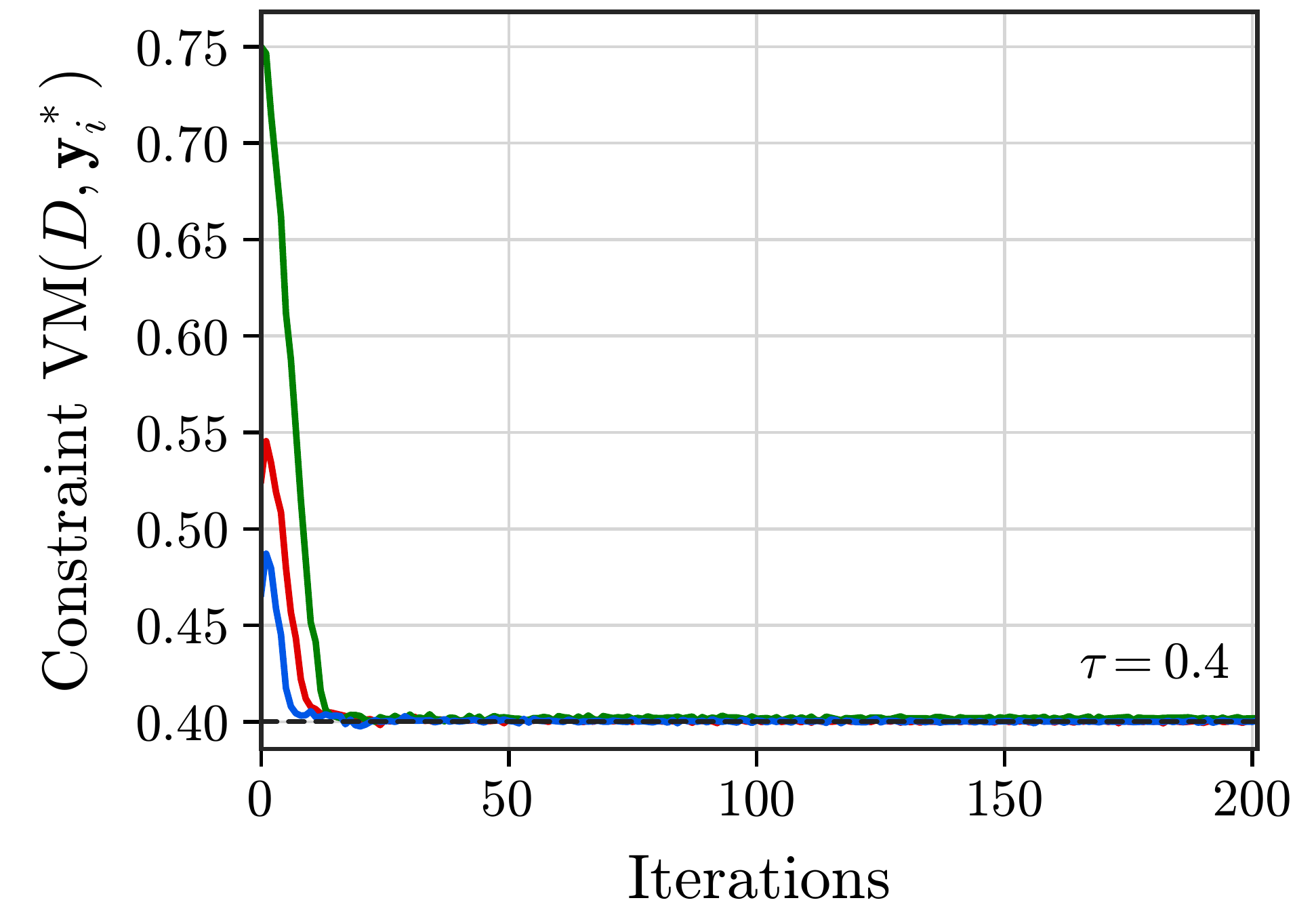}    
    \caption{Optimization histories of the volume \(\operatorname{Vol}(D)\)
    (left) and the constraint \(\operatorname{VM}(D,\by_i^\ast)\) 
    on the von Mises stress (right) for the three realizations
    \(\by_i^\ast\), \(i=1,2,3\).}
    \label{fig:samples_histories}
\end{figure}

To illustrate how the external temperature affects the optimized
shape, we select three vectors \(\by_i^\ast\), \(i=1,2,3\), from
a uniform sample on \([-1/2,1/2]^M\). The corresponding temperature
fields have their hottest regions on the left, in the center, and
on the right, respectively. For each of these fixed parameter
vectors, we solve the deterministic problem of minimizing the
volume subject to \(\operatorname{VM}(D,\by_i^\ast)\leq 0.4\).
Figure~\ref{fig:samples_shapes} shows the temperature snapshots and 
the corresponding optimized shapes. The respective optimization 
histories are found in Figure~\ref{fig:samples_histories}.
Note that, here and in the following numerical experiments, 
we always perform \(200\) iterations in the shape optimization 
algorithm.
   
The location of the hottest region significantly
influences the resulting shape. In the cases
considered, the optimized shapes are asymmetric,
retaining more material on the side that is heated
more strongly. Indeed, the concentration of material
on a specific body part limits the deformation caused
by the thermal expansion. This in turn reduces the local
stress concentrations by distributing stresses over a
larger area.

\subsection{Sampling methods}
To approximate the integrals over \(\square\), 
we use quasi-Monte Carlo sampling based on Halton 
or Sobol points on one hand and the anisotropic 
Gaussian sparse-grid quadrature rule on the other.
To this end, let \(Q_N^{(q)}\) denote the sampling
rule with \(N\) points. The index \(q\in\{\mathrm{Halton},
\mathrm{Sobol},\mathrm{SG}\}\) denotes the sampling
method under consideration. For an integrand \(F(D,\by)\), 
we set
\[
    Q_N^{(q)}[F](D)
:= \sum_{i=1}^{N} w_i^{(q)}
F(D,\by_i^{(q)}) \approx \mE_M[F](D),
\]
where \(\by_i^{(q)}\in\square\) and \(w_i^{(q)}\in\mR\)
are the sampling points and their weights, respectively.
Specifically, we approximate \(\mE_M[\operatorname{VM}](D)\) 
by \(Q_N^{(q)}[\operatorname{VM}](D)\) and use the same
sampling method also for its shape derivative.

In the case of the quasi-Monte Carlo sampling, we 
use either scrambled Halton points or interlaced 
Sobol points with interlacing factor \(\alpha=2\), 
see \cite{KN2016} for the latter. The Sobol points 
are generated using the Python generator QMC4PDE%
\footnote{\url{https://people.cs.kuleuven.be/~dirk.nuyens/qmc4pde/}}.
In both cases, the samples are shifted from \([0,1]^M\)
to \(\square\), and the weights are constant and given by
\(w_i^{(q)}=1/N\). Additionally, we also employ the anisotropic 
sparse-grid quadrature, the construction of which is based on 
Gauss--Legendre rules as described in \cite{HHPS2018}. The 
respective points and weights are computed using the SPQR 
package\footnote{\url{https://github.com/muchip/SPQR}}.
The anisotropy weights are determined from the space-time
\(L^2\)-norms of the Karhunen--Lo\`eve modes.

To assess the accuracy of the sampling methods
when used in the shape optimization, we compare 
the three rules on the initial shape \(D_0\), keeping 
the spatial and temporal discretizations fixed. For the 
Halton and Sobol, we take \(N=2^k\) sampling points 
for \(k=3,\ldots,14\). For the sparse-grid rule, the 
levels~1--6 yield \(N=5,25,161,845,3\,943,16\,983\)
sampling points, respectively. The level~7 sparse-grid 
rule \(Q_{\mathrm{ref}}:= Q_{66\,841}^{(\mathrm{SG})}\) 
serves as the reference.

\begin{figure}[!htbp]
  \centering
  \includegraphics[width=\linewidth]{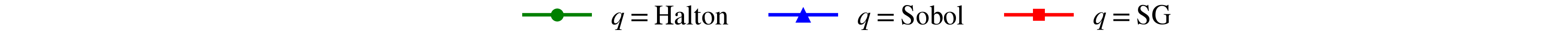}\\[0.5ex]
  \includegraphics[width=0.49\linewidth]{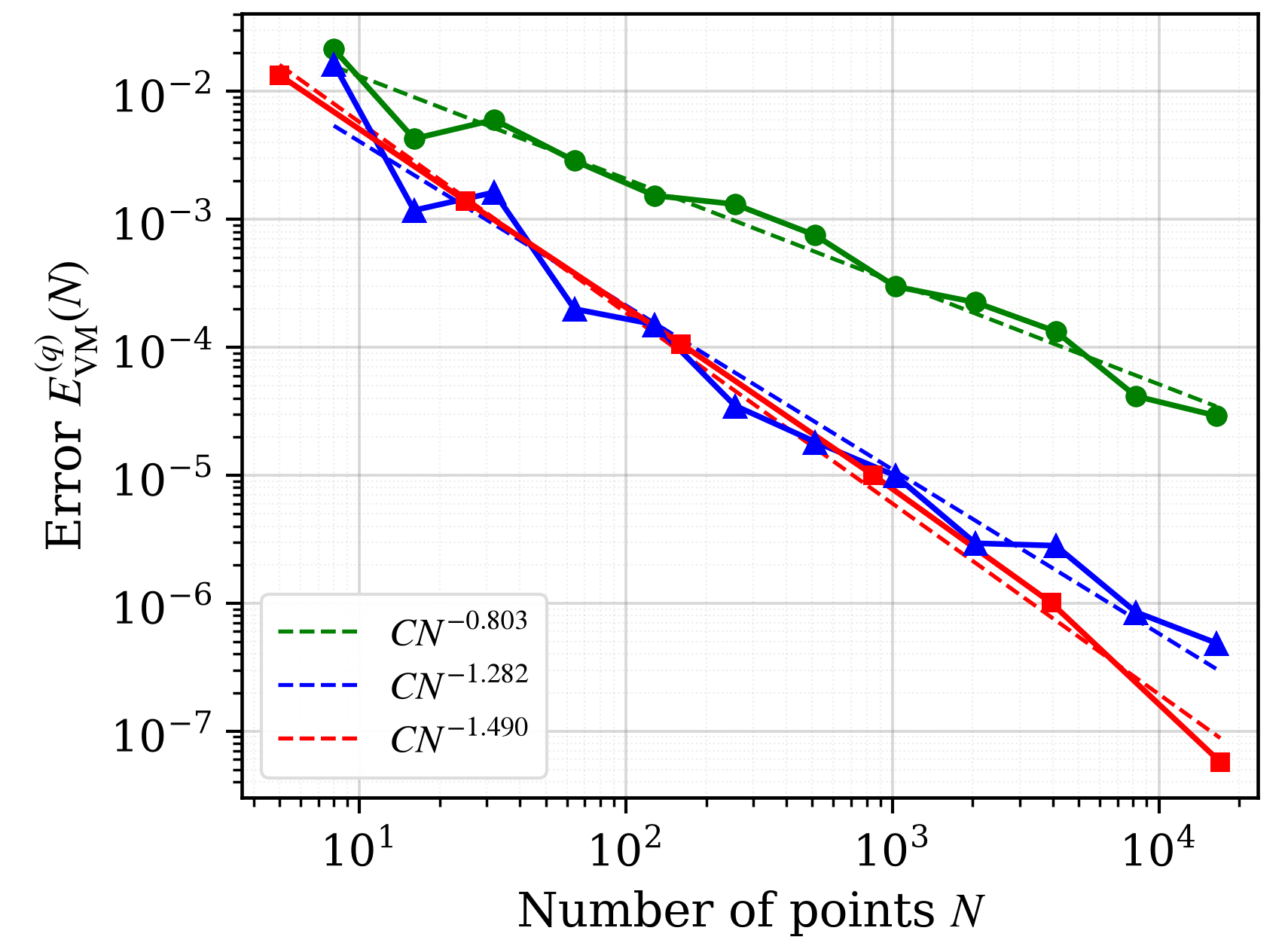}\hfill
  \includegraphics[width=0.49\linewidth]{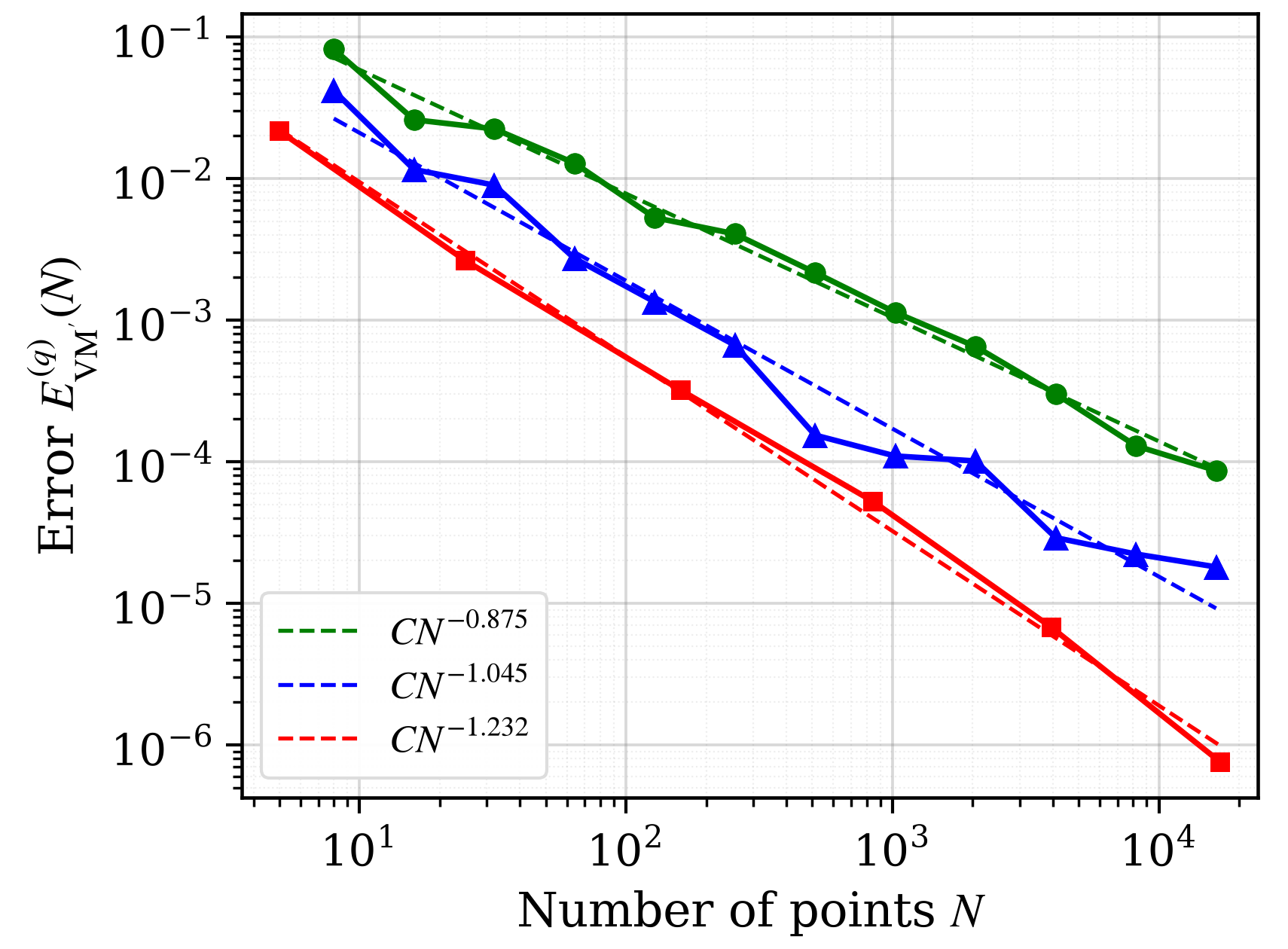}
 
    \caption{Relative sampling errors \(E_{\mathrm{VM}}^{(q)}(N)\)
        in the expected von Mises functional (left) and    
        \(E_{\mathrm{VM}'}^{(q)}(N)\) 
        in its shape gradient (right). The green graph 
        corresponds to the sampling by Halton points, the 
        blue one to the sampling by Sobol points, and the 
        red one to the sparse-grid quadrature rule.
    }
  \label{fig:quadrature_convergence}
\end{figure}

Figure~\ref{fig:quadrature_convergence} shows 
the relative errors
\[
    E_{\mathrm{VM}}^{(q)}(N) := 
    \frac{
       \bigl|(Q_N^{(q)}-Q_{\mathrm{ref}})
        [\operatorname{VM}](D_0)\bigr|
    }{
        \bigl|Q_{\mathrm{ref}}[\operatorname{VM}](D_0)\bigr|
    }
    \quad\text{and}\quad
     E_{\mathrm{VM}'}^{(q)}(N):=
    \frac{
        \bigl\|(Q_N^{(q)}-Q_{\mathrm{ref}})
        [\operatorname{VM}'](D_0)\bigr\|_{\ell,*}
    }{
        \bigl\|Q_{\mathrm{ref}}[\operatorname{VM}'](D_0)
        \bigr\|_{\ell,*}
    }
\]
Here, \(\|\cdot\|_{\ell,*}\) denotes the dual 
norm on the discrete space of normal velocities equipped 
with the weighted \(H^1(\Dbox)\)-inner product used for 
regularization, see \cite[Section~4.5]{CRMATH_2023__361_G8_1267_0}. 
The reported errors may be affected by the finite accuracy 
of the reference quadrature and by the stopping tolerance 
of the iterative solver for the nonlinear heat equation. 
For the functional and its shape derivative, respectively, the 
fitted exponents \(p\) in the rate \(CN^{-p}\) of convergence
are \(p=0.803\) and \(p=0.875\) in case of Halton points, and 
\(p=1.282\) and \(p=1.045\) in case of interlaced Sobol points. 
The anisotropic sparse-grid rule results in the highest rates 
in both cases, namely \(p=1.490\) for the functional and 
\(p=1.232\) for its shape derivative.

\subsection{Quadrature-based shape optimization}
We compare the optimized shapes obtained 
with sparse-grid, Halton, and Sobol sampling.
We use \(N=5,25,161\) points for the sparse-grid
sampling and \(N=8,32,128\) points for the Halton
and the Sobol rules sampling. The shape obtained by
using the sparse-grid sampling with \(N=845\) 
points serves as the reference.

The numerical simulations were performed on a server
equipped with two 64-core AMD EPYC 7763 processors
at \(2.45\,\mathrm{GHz}\). The computations were
parallelized with respect to the number of samples 
using \(128\) MPI processes. For computing the 
reference shape, approximately \(38\) hours 
were needed to perform the \(200\) optimization 
iterations.

\begin{figure}[htb]
    \centering
    \includegraphics[width=0.9\linewidth]{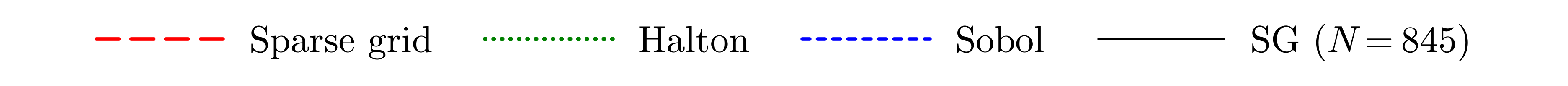}
    \\[0.5ex]
    \begin{minipage}[t]{0.47\linewidth}
        \centering
        \includegraphics[width=0.75\linewidth]{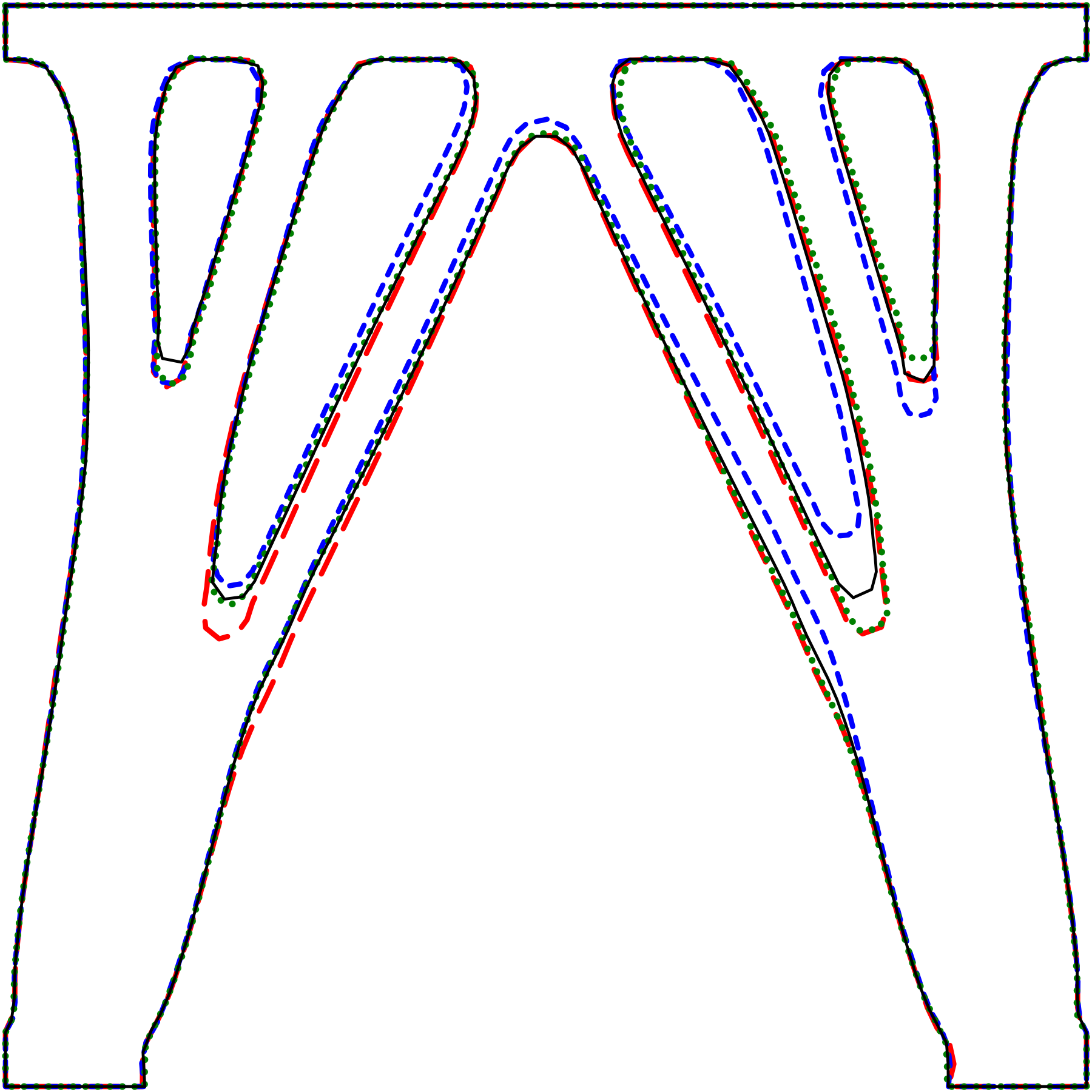}
        \\[0.5ex]
        {\small (a) SG (5), Halton (8), Sobol (8)}
    \end{minipage}\hfill
    \begin{minipage}[t]{0.47\linewidth}
        \centering
        \includegraphics[width=0.75\linewidth]{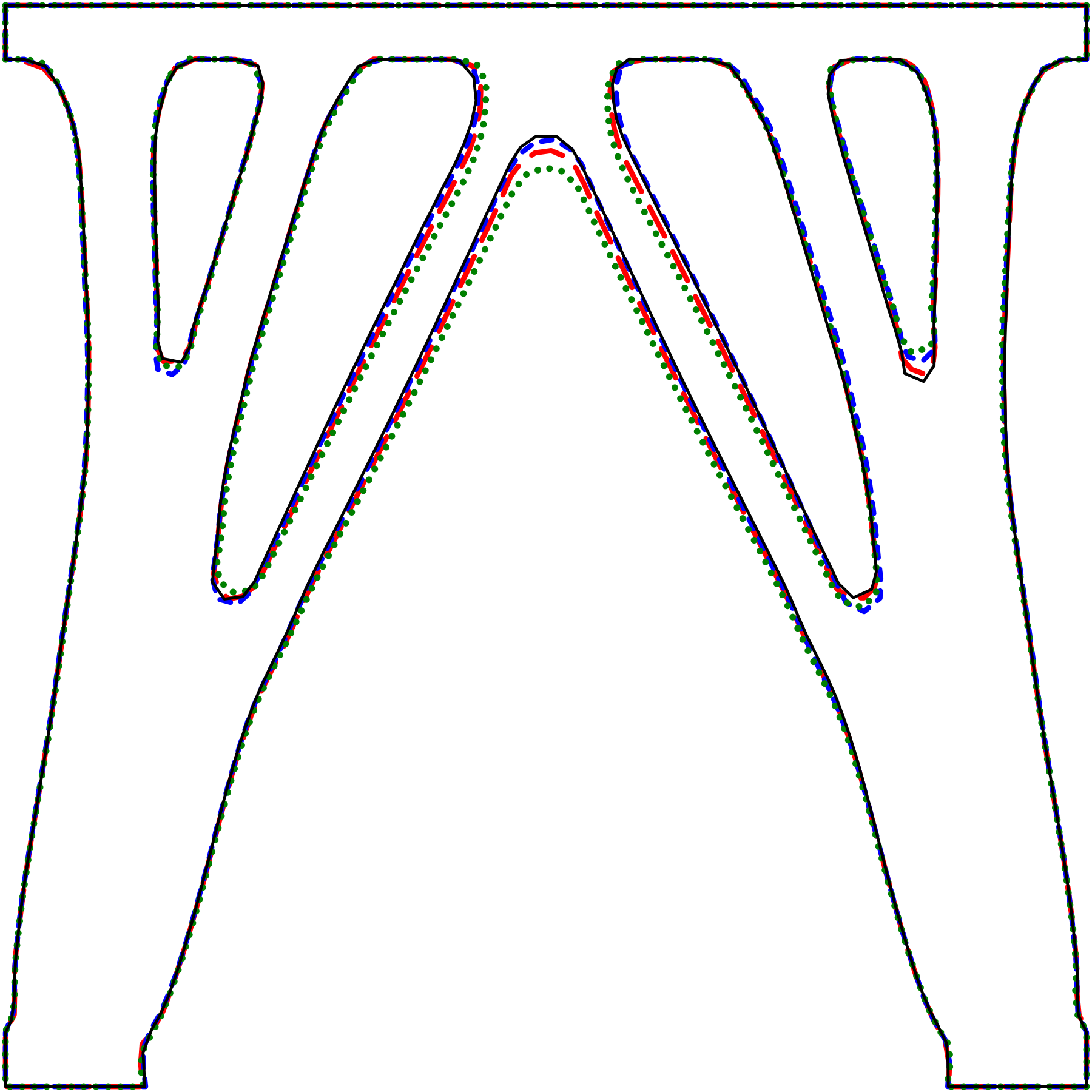}
        \\[0.5ex]
        {\small (b) SG (25), Halton (32), Sobol (32)}
    \end{minipage}
    \\[2ex]
    \begin{minipage}[t]{0.47\linewidth}
        \centering
        \includegraphics[width=0.75\linewidth]{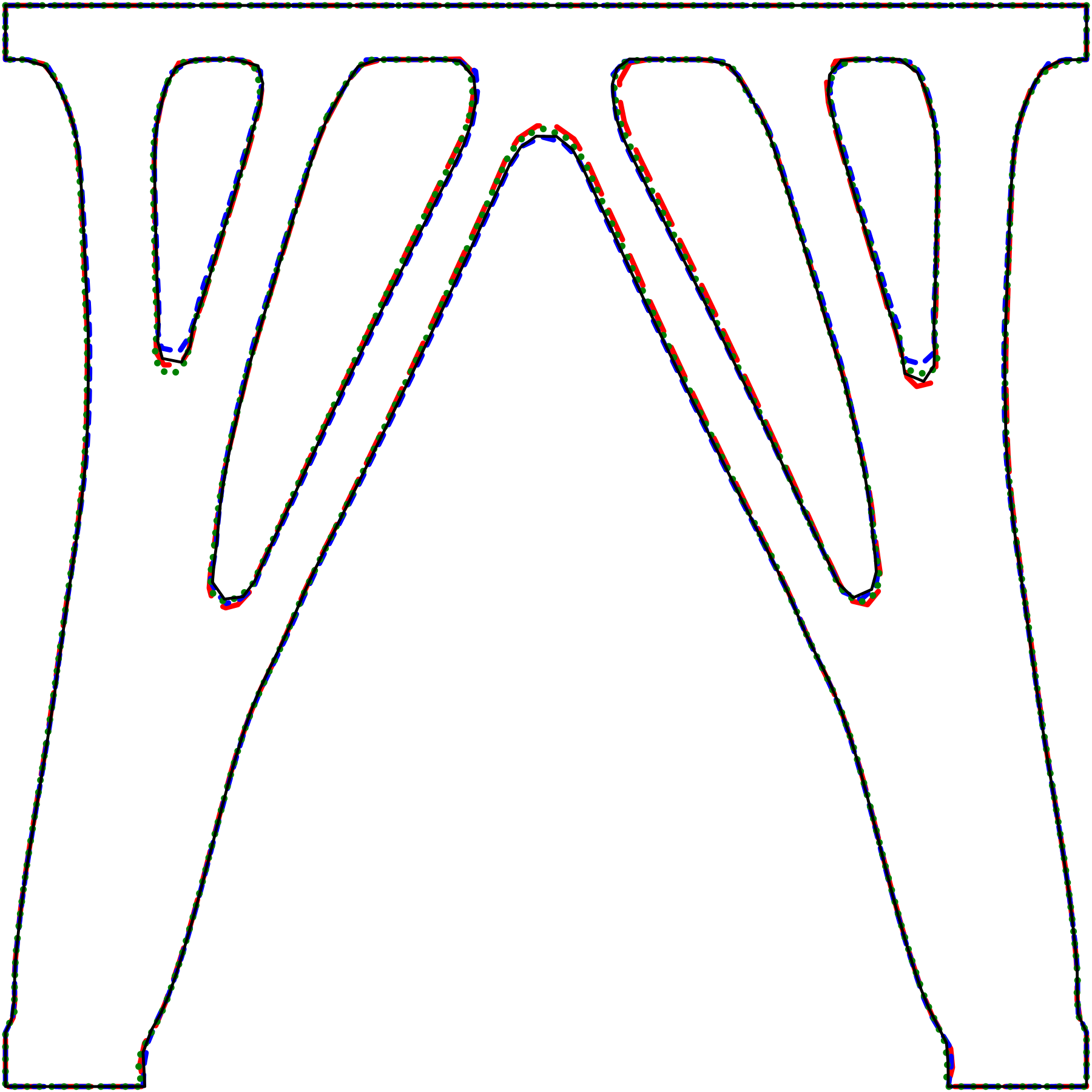}
        \\[0.5ex]
        {\small (c) SG (161), Halton (128), Sobol (128)}
    \end{minipage}\hfill
    \begin{minipage}[t]{0.47\linewidth}
        \centering
        \includegraphics[width=0.75\linewidth]{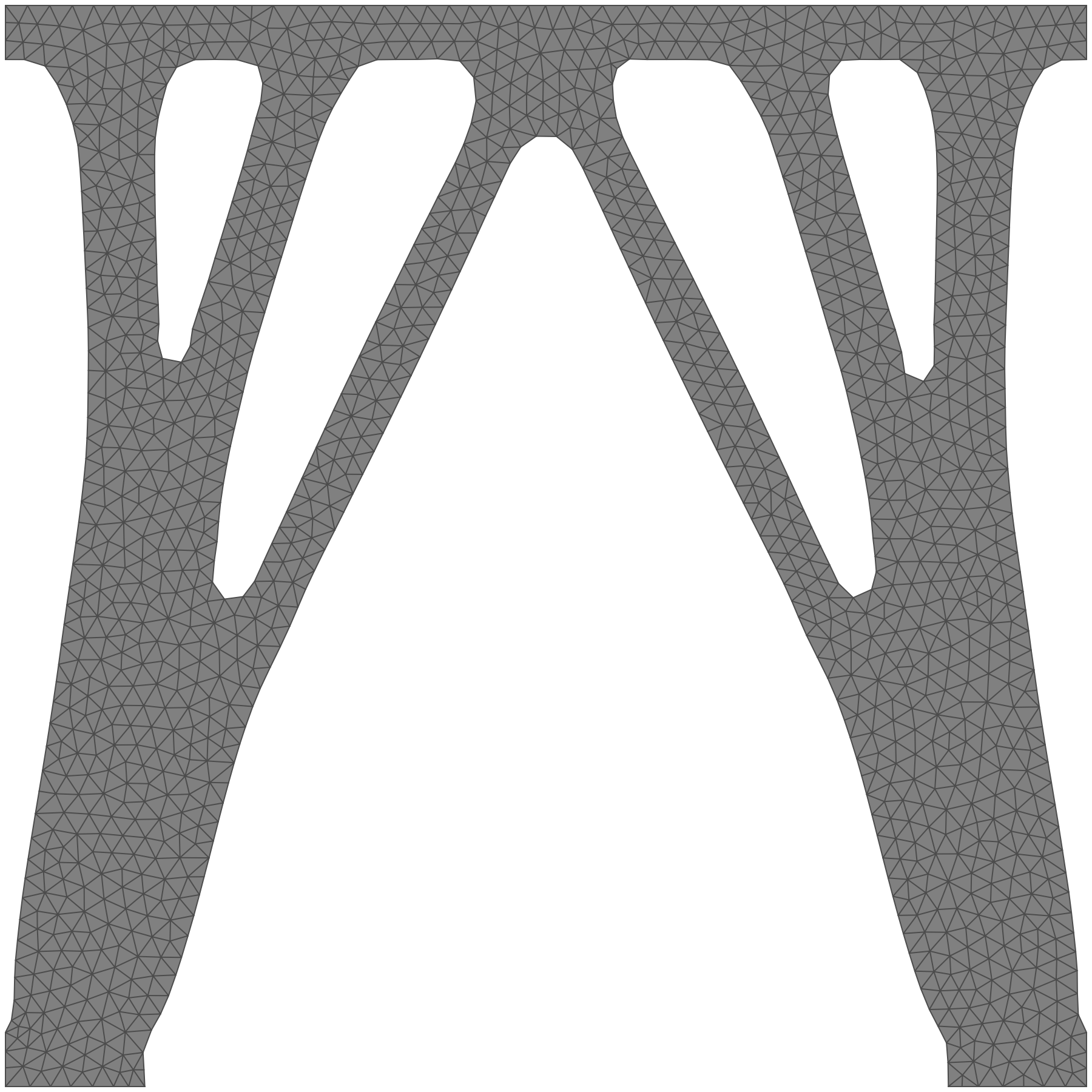}
        \\[0.5ex]
        {\small (d) SG (845)}
    \end{minipage}
    \caption{Boundaries of the optimized shapes for three sampling
    budgets (a)--(c) and the finite element mesh of the
    reference shape obtained using sparse-grid quadrature
    with \(N=845\) points (d). The boundary of the reference
    shape is shown in black in (a)--(c).}
    \label{fig:quadrature-shapes}
\end{figure}

\begin{figure}[p]
    \centering
    \includegraphics[width=\linewidth]{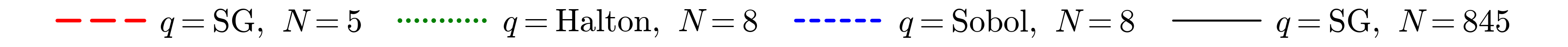}
    \\[0.5ex]    \includegraphics[width=0.49\linewidth,height=0.215\textheight,keepaspectratio]
    {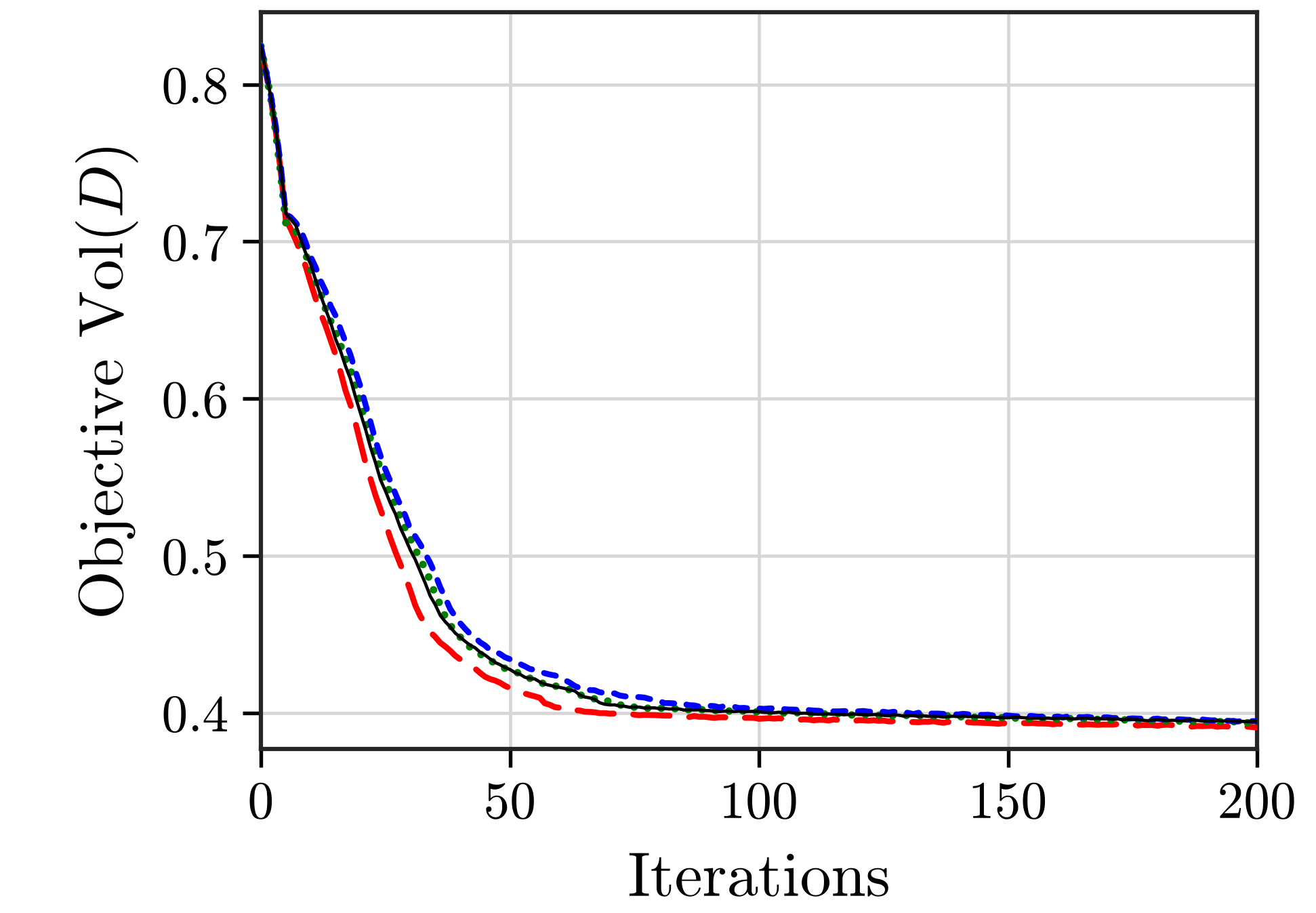}
    \hfill
    \includegraphics[width=0.49\linewidth,height=0.21\textheight,keepaspectratio]
    {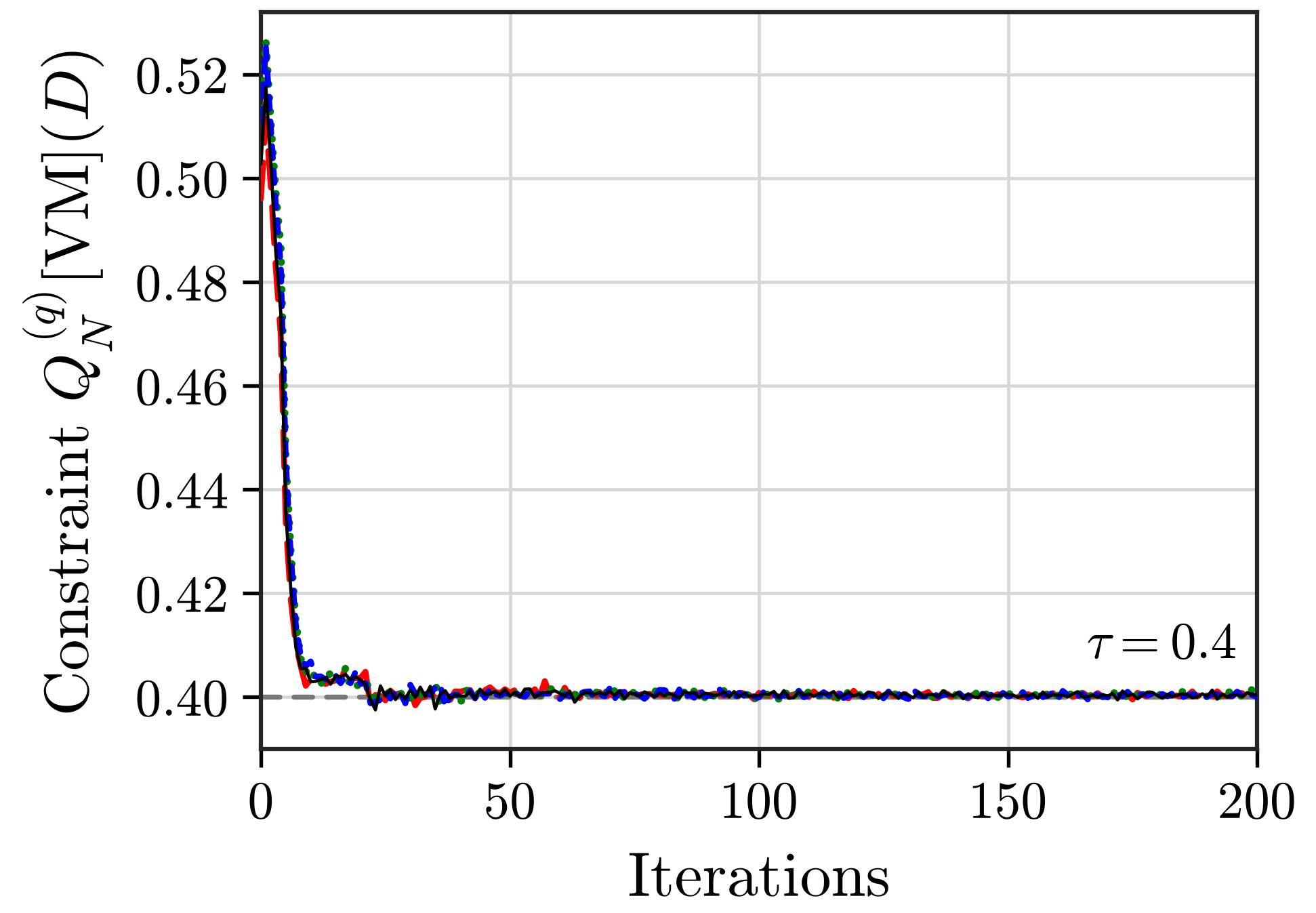}
    \\[1.5ex]
    \includegraphics[width=\linewidth]{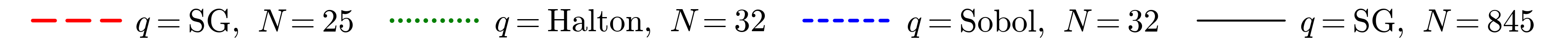}
    \\[0.5ex]
    \includegraphics[width=0.49\linewidth,height=0.21\textheight,keepaspectratio]
    {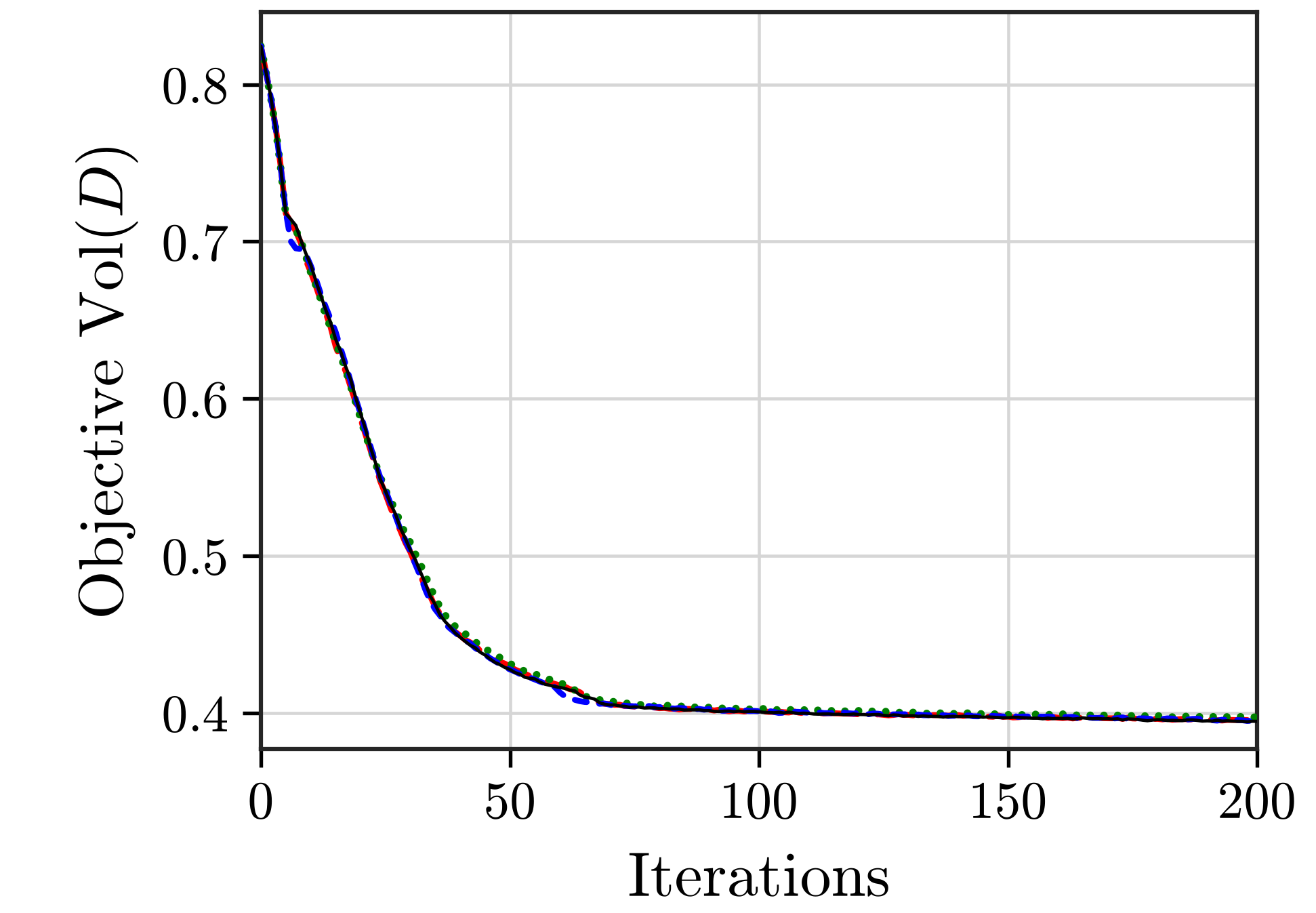}
    \hfill
    \includegraphics[width=0.49\linewidth,height=0.21\textheight,keepaspectratio]
    {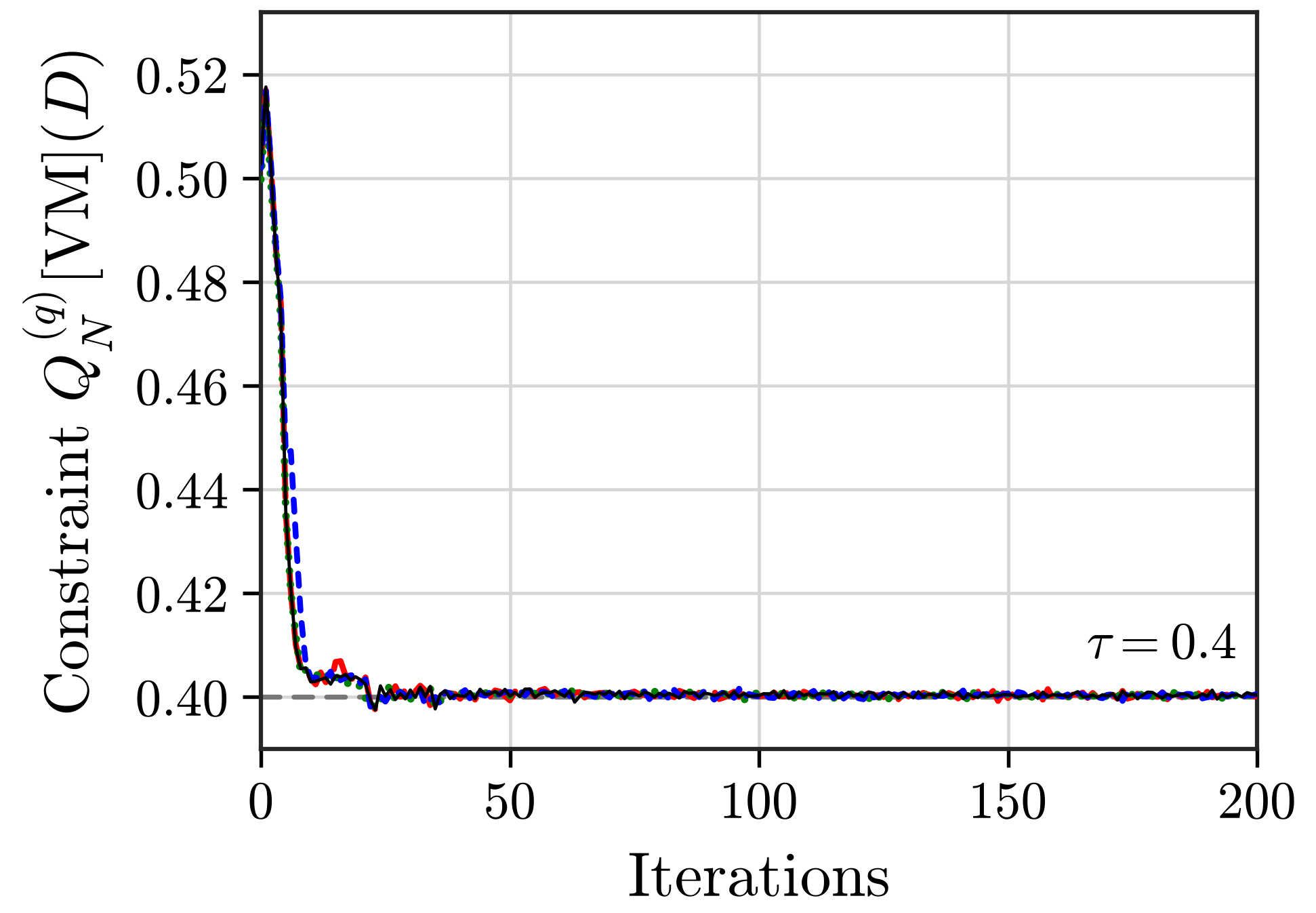}
    \\[1.5ex]
    \includegraphics[width=\linewidth]{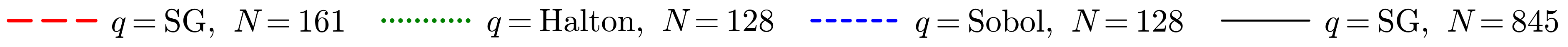}
    \\[0.5ex]
    \includegraphics[width=0.49\linewidth,height=0.21\textheight,keepaspectratio]
    {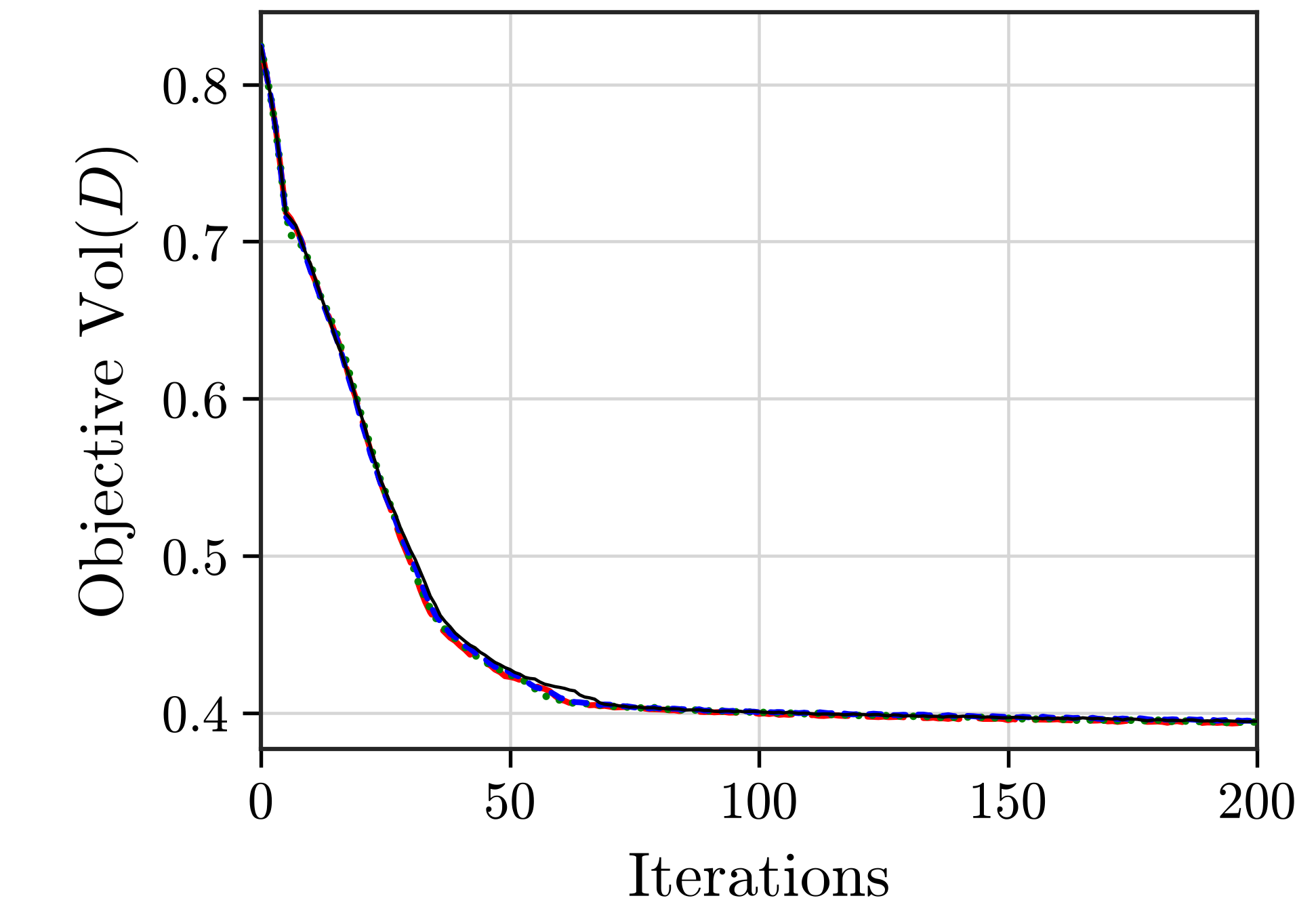}
    \hfill
    \includegraphics[width=0.49\linewidth,height=0.21\textheight,keepaspectratio]
    {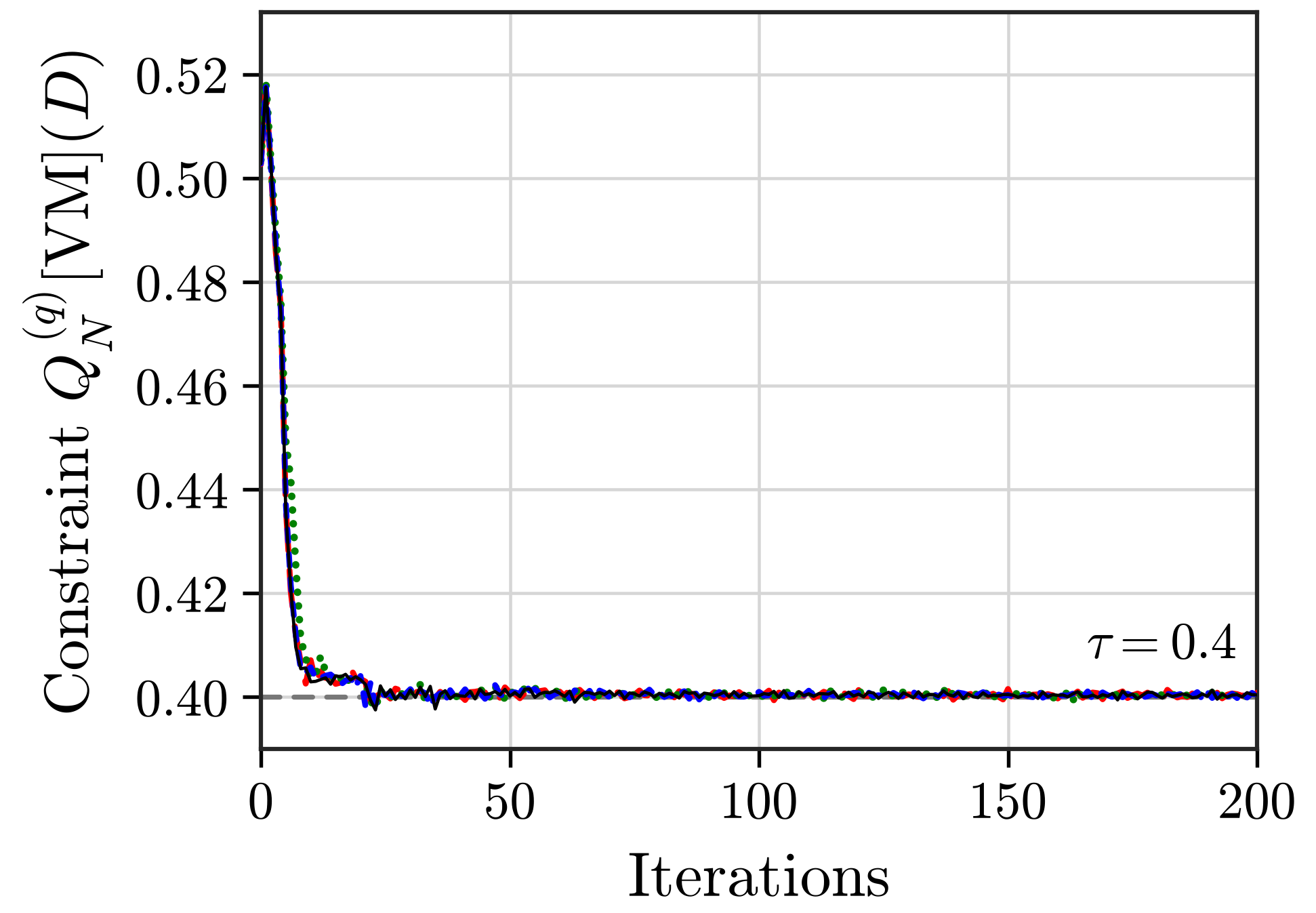}
    \caption{Optimization histories for the quadratures in
    Figure~\ref{fig:quadrature-shapes} (a)--(c), in the same order
    from top to bottom. Each row shows the volume \(\operatorname{Vol}(D)\)
    (left) and the quadrature approximation
    \(Q_N^{(q)}[\operatorname{VM}](D)\) of the expected von Mises
    functional (right). The reference optimization history obtained
    by sparse-grid quadrature with \(N=845\) points is shown in
    black in each row.}
    \label{fig:quadrature-histories}
\end{figure}

Figure~\ref{fig:quadrature-shapes} compares the
optimized boundaries with the reference boundary
and shows the finite element mesh of the reference
shape. As the number of sampling points increases, 
the optimized shapes agree more closely with the 
reference shape. Figure~\ref{fig:quadrature-histories} 
shows the corresponding optimization histories, where 
it can clearly be seen that the shape optimization
procedure has always been completed.

\section{Conclusion}\label{sct:conclusio}
We have considered the volume minimization of a 
thermoelastic body with temperature-dependent 
material parameters in case of an uncertain 
external temperature under a constraint on the 
expectation of the squared \(L^2\)-norm of the 
von Mises stress. Through the parametrization of 
the random external temperature by a truncated 
Karhunen--Lo\`eve expansion we were able to 
approximate both the constraint and its 
adjoint-based shape derivative by high-dimensional 
sampling methods and incorporated these approximations
into a level-set based shape optimization algorithm.

Numerical tests verified that the anisotropic sparse-grid 
sampling gives the highest convergence rate with respect 
to the number of sampling points in comparison with 
quasi-Monte Carlo sampling based on Halton or Sobol points
for both the expected functional and its shape derivative.
In the optimization, the three sampling methods captured 
the main geometric features of the shapes even with the 
smallest numbers of sampling points tested. The optimized 
shapes obtained with the three sampling methods coincided 
more closely as the number of quadrature points increased.

The provided numerical examples show that the combination 
of an efficient sampling method for the high-dimensional 
random parameter and a level-set based shape optimization 
method makes the numerical solution of this computationally 
demanding problem feasible in practice.
\nolinenumbers 
\bibliographystyle{plain} 
\bibliography{references}
\end{document}